\documentclass[11pt]{amsart}

\usepackage[a4paper,hmargin=2.7cm,vmargin=2.5cm]{geometry}
\usepackage{amsmath,amssymb,amsthm,mathtools}
\usepackage{enumitem}
\usepackage{booktabs}
\usepackage{microtype}
\usepackage[dvipsnames]{xcolor}
\usepackage[colorlinks=true,linkcolor=MidnightBlue,citecolor=MidnightBlue,urlcolor=MidnightBlue]{hyperref}

\newcommand{\R}{\mathbb{R}}
\newcommand{\Z}{\mathbb{Z}}
\newcommand{\E}{\mathbb{E}}
\newcommand{\Sph}{S^{n-1}}
\newcommand{\HH}{\mathcal{H}}
\newcommand{\F}{\mathcal{F}}
\newcommand{\gS}{\nabla_{\!S}}
\newcommand{\lS}{\Delta_{S}}
\newcommand{\PY}{\mathcal{P}_{Y}}
\newcommand{\Dn}{\mathcal{D}_n}
\newcommand{\cA}{\mathcal{A}}
\newcommand{\cB}{\mathcal{B}}
\newcommand{\cC}{\mathcal{C}}
\newcommand{\cZ}{\mathcal{Z}}
\newcommand{\cQ}{\mathcal{Q}}
\newcommand{\pch}[2]{\langle #1\rangle_{#2}}
\newcommand{\loc}{\mathrm{loc}}
\newcommand{\zon}{\mathrm{zon}}
\DeclareMathOperator{\diver}{div}
\DeclareMathOperator{\tr}{tr}
\DeclareMathOperator{\adj}{adj}
\DeclareMathOperator{\diag}{diag}
\DeclareMathOperator{\sgn}{sgn}
\DeclareMathOperator*{\esssup}{ess\,sup}

\theoremstyle{plain}
\newtheorem{theorem}{Theorem}[section]
\newtheorem{proposition}[theorem]{Proposition}
\newtheorem{lemma}[theorem]{Lemma}
\newtheorem{corollary}[theorem]{Corollary}
\theoremstyle{definition}

\theoremstyle{remark}
\newtheorem{remark}[theorem]{Remark}
\numberwithin{equation}{section}
\setlist[enumerate]{label=\textup{(\roman*)},leftmargin=*,widest=iii}

\makeatletter
\renewcommand{\subsection}{\@startsection{subsection}{2}%
  \z@{.95\linespacing\@plus.35\linespacing\@minus.15\linespacing}%
  {.35\linespacing\@plus.1\linespacing}{\normalfont\bfseries}}
\makeatother
\begin{document}

\title[Homogeneous solutions and $p$-torsion]{Homogeneous solutions and rigidity\\ for the $p$-torsion equation}
\author{Cristian Enache}
\address{Department of Mathematics and Statistics\\
American University of Sharjah\\
\newline\hspace*{\parindent}Sharjah, United Arab Emirates}
\email{cenache@aus.edu}
\date{}
\hypersetup{pdfauthor={Cristian Enache},pdftitle={Homogeneous solutions and rigidity for the p-torsion equation}}

\begin{abstract}
Let $u$ be the $p$-torsion function of a bounded convex domain $\Omega\subset\R^n$, $n\ge2$, and put $M=\max_\Omega u$ and $q=p/(p-1)$. For $p=2$, A.~Henrot, C.~Nitsch, P.~Salani and C.~Trombetti proved that $\sqrt{M-u}$ is convex if and only if $\Omega$ is an ellipsoid. Following their suggestion, we ask for which domains $(M-u)^{1/q}$ is convex.

For each fixed $n\ge2$ we prove that this property characterizes balls when $0<|p-2|$ is sufficiently small. Under the convexity assumption, $M-u$ extends, after a translation, to a $q$-homogeneous solution of $\Delta_pv=1$ in $\R^n$. We show that, for these values of $p$, every $q$-homogeneous weak solution of this equation is a positive multiple of the $q$-th power of the distance to a proper linear subspace.

In the plane we classify all $q$-homogeneous solutions for every $p>1$. For $p\ne2$, the convexity of $(M-u)^{1/q}$ characterizes discs if and only if $p\le9/2$. Apart from the quadratic case, sign-changing $q$-homogeneous solutions exist precisely for $1<p<9/8$.

For $n\ge3$ we construct $1+\sum_{m=2}^n\lfloor n/m\rfloor$ branches of smooth uniformly convex domains for which $(M-u)^{1/q}$ is convex. They bifurcate from the ball at $p_3=3(n+1)/n$. Apart from the ball, none of these domains has a centre of symmetry. If $3\le n\le13$, the convexity condition characterizes balls in a fixed Hausdorff neighbourhood of the unit ball for $p_3-\varepsilon_n<p\le p_3$, with $\varepsilon_n>0$. If $n\ge14$, bifurcation occurs on both sides of $p_3$.
\end{abstract}

\maketitle

\section{Introduction}\label{sec:intro}

\subsection{The theorem of Henrot, Nitsch, Salani and Trombetti}
Let $\Omega\subset\R^n$, $n\ge2$, be a bounded convex domain. Its torsion function $u\in C^\infty(\Omega)\cap C(\overline\Omega)$ is the solution of
\[
 -\Delta u=1\quad\text{in }\Omega,\qquad u=0\quad\text{on }\partial\Omega .
\]
Let $M\coloneqq \max_\Omega u$ and $v\coloneqq M-u$. In $B_R(0)$ we have $v(x)=|x|^2/(2n)$. More generally, in an ellipsoid centred at the origin, $v$ is a positive definite quadratic form, so $\sqrt v$ is convex. The converse was proved by A.~Henrot, C.~Nitsch, P.~Salani and C.~Trombetti \cite{HNST}.

\begin{theorem}[{\cite[Theorem~2.1]{HNST}}]\label{thm:HNST}
Let $\Omega$ be a bounded convex domain. If $\sqrt v$ is convex in $\Omega$, then $\Omega$ is an ellipsoid.
\end{theorem}

The proof in \cite{HNST} uses an expansion in spherical harmonics about a maximum point of $u$. We give a proof based on dilations, since we shall use the same comparison for the $p$-Laplacian.

\begin{proof}
By the maximum principle, $u>0$ in $\Omega$. Taking a maximum point of $u$ as the origin, we have $v(0)=0$, $Dv(0)=0$ and $\Delta v=1$ in $\Omega$. For any fixed $t\in(0,1)$, the convexity of $\sqrt v$ gives
\[
 \sqrt{v(tx)}\le t\sqrt{v(x)},\qquad x\in\Omega.
\]
Thus $v(x)-t^{-2}v(tx)$ is a nonnegative harmonic function which vanishes at the origin. By the strong minimum principle it vanishes identically. It follows from Taylor's formula that
\[
 v(x)=\lim_{t\downarrow0}\frac{v(tx)}{t^2}=\frac12 x^TD^2v(0)x\eqqcolon Q(x).
\]
Since $u=0$ on $\partial\Omega$ and $\Omega$ is bounded, $Q$ is positive definite and $\Omega=\{Q<M\}$ is the interior of an ellipsoid.
\end{proof}

\subsection{The \texorpdfstring{$p$}{p}-Laplacian and the comparison argument}\label{subsec:comparison}
Throughout the paper we assume that $1<p<\infty$ and put $q\coloneqq p/(p-1)$. We write $\F_p(\xi)\coloneqq|\xi|^{p-2}\xi$ for $\xi\ne0$, $\F_p(0)=0$ and $\Delta_p u\coloneqq\diver\F_p(Du)$. The $p$-torsion function of $\Omega$ is the unique $u\in W^{1,p}_0(\Omega)$ satisfying
\[
 \int_\Omega \F_p(Du)\cdot D\varphi\,dx=\int_\Omega\varphi\,dx\qquad\text{for all }\varphi\in W^{1,p}_0(\Omega),
\]
that is, $-\Delta_pu=1$ weakly in $\Omega$ with zero boundary values.

Put $M\coloneqq\esssup_\Omega u$ and $v\coloneqq M-u$. In the ball $B_R(0)$ we have
\[
 u(x)=\frac{R^q-|x|^q}{q\,n^{q-1}},\qquad v(x)=\frac{|x|^q}{q\,n^{q-1}}.
\]
Thus $v^\vartheta$, $\vartheta>0$, is convex in a ball if and only if $\vartheta\ge1/q$. By a theorem of S.~Sakaguchi \cite[Theorem~2]{Sakaguchi}, $u^{1/q}$ is concave in every smooth bounded convex domain.

In \cite[Section~4]{HNST}, Henrot, Nitsch, Salani and Trombetti raised the question of extending Theorem~\ref{thm:HNST} to the $p$-Laplacian and conjectured that the appropriate exponent is $1/q=(p-1)/p$. We shall see in Section~\ref{sec:reduction} that no smaller positive exponent is possible in any bounded convex domain. We thus ask
\par\smallskip
\noindent\emph{For which bounded convex domains $\Omega$ is $(M-u)^{1/q}$ convex?}\par
\smallskip
Here and below, we say that $(M-u)^{1/q}$ is convex if it agrees almost everywhere in $\Omega$ with a convex function. For $p=2$ this is property~(A) of \cite[Definition~2.1]{HNST}.

Suppose now that $v^{1/q}$ is convex. As we shall see in Proposition~\ref{prop:reduction}, $u$ has a continuous representative on $\overline\Omega$ which vanishes on $\partial\Omega$ and attains its maximum in $\Omega$. Taking a maximum point as the origin, we obtain as before
\begin{equation}\label{eq:rescalep}
 v_t(x)\coloneqq \frac{v(tx)}{t^q}\le v(x)\qquad(x\in\Omega,\ 0<t<1).
\end{equation}
Since $(q-1)(p-1)=1$, we have $\Delta_pv_t=\Delta_pv=1$. For $p\ne2$, however, comparison at the origin presents a difficulty. Indeed, putting $H_p(\xi)\coloneqq|\xi|^p/p$ and subtracting the equations, we obtain
\begin{equation}\label{eq:lineardiff}
 \diver\big(A\,D(v-v_t)\big)=0,\qquad
 A\coloneqq \int_0^1 D^2H_p\big((1-s)Dv_t+sDv\big)\,ds,
\end{equation}
in any ball where the segment joining $Dv_t$ and $Dv$ stays uniformly away from zero almost everywhere. The eigenvalues of $D^2H_p(\xi)$ are $|\xi|^{p-2}$ and $(p-1)|\xi|^{p-2}$ for $\xi\ne0$. Since $v^{1/q}$ is locally Lipschitz and vanishes at $0$, the chain rule gives $|Dv|+|Dv_t|=O(|x|^{q-1})$ almost everywhere near $0$. Thus we lose the lower ellipticity bound for $p>2$ and the upper bound for $p<2$.

We look for a point of contact on each level $v=a$, $0<a<M$. If $v_t<v$ everywhere on this compact level set, the comparison principle would give $v_t+\varepsilon\le v$ in $\{v<a\}$ for some $\varepsilon>0$, a contradiction at $0$. Near a point of contact, convexity gives $x\cdot Dv\ge v$ and $x\cdot Dv_t\ge v_t$ almost everywhere. Thus \eqref{eq:lineardiff} is uniformly elliptic there. The strong minimum principle gives $v_t=v$ in a neighbourhood of each point of contact. Since the level set is connected, $v_t=v$ on the whole level. This leads us to the problem
\begin{equation}\label{eq:homeq}
 \Delta_pv=1\ \text{ in }\R^n,\qquad v(tx)=t^qv(x)\ \text{ for } t>0 .
\end{equation}
Indeed, since $v=M$ on $\partial\Omega$, we obtain $v=M\rho_\Omega^q$ in $\Omega$, where $\rho_\Omega$ is the gauge of $\Omega$. With $K\coloneqq(qM)^{-1/q}\Omega$, this becomes $v=\rho_K^q/q$ and the formula extends $v$ to a solution of \eqref{eq:homeq}. Conversely, if $K$ is a bounded convex domain containing $0$ and $v=\rho_K^q/q$ solves \eqref{eq:homeq}, then $u=1/q-v$ is its $p$-torsion function and $(M-u)^{1/q}=q^{-1/q}\rho_K$ is convex.

For $p=2$, $v-|x|^2/(2n)$ is harmonic and homogeneous of degree two. Thus the solutions of \eqref{eq:homeq} are precisely the quadratic forms $Q_B(x)\coloneqq \tfrac12x^TBx$ with $B$ symmetric and $\tr B=1$. The positive definite ones correspond to ellipsoids.

For a class of fully nonlinear elliptic equations, C.~Enache and S.~Sakaguchi \cite[Theorem~2.1]{ES} characterized ellipsoids by requiring the solution to be constant on an interior hypersurface homothetic to the boundary. For $n\ge3$ and $1<p<n$, P.~Salani \cite[Theorem~1.2]{Salani} proved that a bounded convex domain is a ball if its exterior $p$-capacitary potential has two homothetic convex level sets. In our problem, the convexity of $(M-u)^{1/q}$ implies that each level set $\{v=a\}$, $0<a<M$, is homothetic to $\partial\Omega$. Whether this forces $\Omega$ to be a ball depends on $p$.

For $p=2$, Q.~Li, J.~Wei, H.~Xu and W.~Zhan \cite[Theorem~1.1]{LWXZ} recently obtained another characterization of ellipses. Let $\Omega$ be a bounded plane domain and let $u\in C^2(\Omega)\cap C(\overline\Omega)$ satisfy $-\Delta u=1$ in $\Omega$ and $u=0$ on $\partial\Omega$. They proved that $\Omega$ is an ellipse if $\int_{\{u=c\}}|Du|^{-1}\,ds$ has the same value for all regular values $c\in(0,M)$, where $M=\max_\Omega u$.

\subsection{Main results}
We first consider the case where $p$ is close to $2$.

\begin{theorem}\label{thm:ball}
For every $n\ge2$ there exists $\delta_n>0$ with the following property. Let $\Omega\subset\R^n$ be a bounded convex domain and let $u$ be its $p$-torsion function. If $0<|p-2|<\delta_n$ and $(M-u)^{1/q}$ is convex in $\Omega$, then $\Omega$ is a ball.
\end{theorem}

We do not assume that $\partial\Omega$ is smooth or that $\Omega$ is close to a ball.

Theorem~\ref{thm:ball} follows from a classification of the nonnegative solutions of \eqref{eq:homeq}. For $1\le k\le n$, write $x=(x',x'')\in\R^k\times\R^{n-k}$ and put
\begin{equation}\label{eq:Vpk}
 V_{p,k}(x)\coloneqq \frac{|x'|^q}{q\,k^{q-1}}.
\end{equation}
Since $\F_p(DV_{p,k})=(x',0)/k$, we have $\Delta_p V_{p,k}=1$ in $\R^n$. For $k=n$ we recover the function $M-u$ in a ball centred at the origin. For $k<n$ the same formula gives a solution independent of the last $n-k$ variables.

Here and below the equations are understood in the weak sense. A Sobolev function $v$ is said to be $q$-homogeneous if, for each $t>0$, $v(tx)=t^qv(x)$ for almost every $x$. For such functions it suffices to impose the equation in $\R^n\setminus\{0\}$ (Lemmas~\ref{lem:homog} and~\ref{lem:testing}).

\begin{theorem}\label{thm:positive}
For every $n\ge2$ there exists $\eta_n^+>0$ such that, if $0<|p-2|<\eta_n^+$, every nonnegative solution of \eqref{eq:homeq} in $W^{1,p}_{\loc}(\R^n)$ coincides almost everywhere, after an orthogonal change of coordinates, with one of the functions $V_{p,k}$, $1\le k\le n$.
\end{theorem}

By Proposition~\ref{prop:reduction}, the solution associated with $\Omega$ in Theorem~\ref{thm:ball} is positive off the origin. Among the functions in \eqref{eq:Vpk}, only $V_{p,n}$ has this property.

We can drop the assumption $v\ge0$ after possibly shrinking the interval about $2$.

\begin{theorem}\label{thm:classification}
For every $n\ge2$ there exists $\eta_n>0$ such that, if $0<|p-2|<\eta_n$, the following assertions hold for every $q$-homogeneous function $v\in W^{1,p}_{\loc}(\R^n)$.
\begin{enumerate}
\item If $\Delta_pv=1$ in $\R^n$, then $v=V_{p,k}\circ R$ almost everywhere for some $1\le k\le n$ and $R\in O(n)$.
\item If $\Delta_pv=0$ in $\R^n$, then $v=0$ almost everywhere.
\end{enumerate}
In particular, every solution in \textup{(i)} has a nonnegative convex representative.
\end{theorem}

For every $p>2$, assertion \textup{(ii)} follows from the Liouville theorem of T.~Lee and J.~Oh \cite[Corollary~1.4]{LO}. Indeed, the continuous representative of $v$ is homogeneous and bounded on the unit sphere. Thus $v(x)=O(|x|^q)$ at infinity. It follows that $v$ is affine and, since $q>1$, it vanishes identically. For $p>2$ close to $2$, see also S.-C.~Lee and T.~Lee \cite[Theorem~1.3]{LeeLee} and J.~Oh \cite[Theorem~1.1]{Oh}.

We prove \textup{(i)} and \textup{(ii)} together for $p$ on either side of $2$. Indeed, if $\Delta_pv=1$ and $c>0$, then $\Delta_p(v/c)=c^{1-p}$. As $p\to2$ and $c\to\infty$, the right-hand side tends to zero. Our compactness argument gives no explicit lower bounds for $\delta_n$, $\eta_n^+$ or $\eta_n$ when $n\ge3$.

In the plane we can classify all the solutions of \eqref{eq:homeq} for every $p>1$. We have already seen that for $p=2$ they are the quadratic forms $Q_B$ with $\tr B=1$.

\begin{theorem}\label{thm:plane}
Let $n=2$ and $1<p<\infty$, $p\ne2$. Up to a rotation, the solutions of \eqref{eq:homeq} in $W^{1,p}_{\loc}(\R^2)$ are precisely the following.
\begin{enumerate}
\item[\textup{(a)}] The functions $V_{p,1}$ and $V_{p,2}$.
\item[\textup{(b)}] For each integer $N$ with $3\le N<\sqrt{2p}$, a solution $v_{p,N}$ which is positive and smooth on $\R^2\setminus\{0\}$ and has positive definite Hessian there. Its group of rotational symmetries is cyclic of order $N$.
\item[\textup{(c)}] For $1<p<9/8$, a sign-changing solution $v_p^\sharp$, smooth on $\R^2\setminus\{0\}$, with exactly six nodal rays.
\end{enumerate}
For each admissible pair $(p,N)$ in \textup{(b)} and each $p$ in \textup{(c)}, the corresponding solution is unique up to rotation.
\end{theorem}

Both \textup{(b)} and \textup{(c)} lead to the equation studied by B.~Andrews \cite{Andrews} for curves shrinking by the power $1/(2p-1)$ of their curvature. Case \textup{(b)} corresponds to the embedded curves of \cite[Theorem~1.5]{Andrews} and case \textup{(c)} to an immersed curve of \cite[Theorem~1.7]{Andrews}. We must determine which of these profiles yield a single-valued solution $v$ of \eqref{eq:homeq}. In case \textup{(c)}, as $x$ goes once around the unit circle, $Dv$ goes twice around the origin in the opposite direction. To recover $v$ we therefore lift $Dv$ to the double cover of the punctured plane.

For each $N\ge3$ the solution $v_{p,N}$ exists if and only if $p>N^2/2$. Taking $N=3$ we obtain the exponent $9/2$ in the following corollary.

\begin{corollary}\label{cor:radii}
Let $n=2$ and $1<p<\infty$, $p\ne2$.
\begin{enumerate}
\item The convexity of $(M-u)^{1/q}$ characterizes discs among bounded convex domains if and only if $p\le9/2$. The same condition is necessary and sufficient for every nonnegative solution of \eqref{eq:homeq} to be a rotation of $V_{p,1}$ or $V_{p,2}$.
\item Every solution of \eqref{eq:homeq} is a rotation of $V_{p,1}$ or $V_{p,2}$ if and only if $9/8\le p\le9/2$.
\end{enumerate}
For every $n\ge2$ and $1<p<9/8$, equation~\eqref{eq:homeq} has a sign-changing solution. In particular, $\eta_n\le7/8$.
\end{corollary}

In the plane the largest admissible values of the constants in Theorems~\ref{thm:ball}, \ref{thm:positive} and~\ref{thm:classification} are
\[
 \delta_2=\eta_2^+=\frac52,\qquad \eta_2=\frac78.
\]
Indeed, at $p=9/8$ the conclusion of Theorem~\ref{thm:classification}\textup{(i)} still holds, but \textup{(ii)} fails. The only other exception to \textup{(ii)} in the plane is $p=2$ (Proposition~\ref{rem:pharmonic}).

The exponent $9/2$ also arises by linearizing \eqref{eq:homeq} at the radial solution. In any dimension $n\ge2$ we look for solutions of the form
\[
 v(x)=\frac{|x|^q}{q\,n^{q-1}}\big(1+w(\theta)\big)^{q-1},\qquad \theta=\frac{x}{|x|}.
\]
By Lemma~\ref{lem:scalar}, the linearization of $\Delta_pv-1$ at $w=0$ is $(\lS+np)/(np)$, where $\lS$ denotes the Laplace--Beltrami operator on $\Sph$. Its kernel is nontrivial precisely when $np=\lambda_j$ for some $j\ge2$, where $\lambda_j\coloneqq j(j+n-2)$. For $j=2$ we have $p=2$, and the quadratic spherical harmonics correspond to infinitesimal deformations of the ball into ellipsoids. For $j=3$ we obtain
\[
 p_3\coloneqq\frac{3(n+1)}{n}.
\]
The kernel now consists of the cubic spherical harmonics. For $n=2$ we recover $p_3=9/2$.

For $n\ge3$ we first construct a branch of domains of revolution. We then consider $t$ congruent regular $m$-simplices centred at the origin and lying in mutually orthogonal $m$-dimensional subspaces of $\R^n$. Their symmetries give one further branch for each pair $(m,t)$ with $2\le m\le n$ and $1\le t\le\lfloor n/m\rfloor$. The total number of branches so obtained is
\[
 N_n\coloneqq 1+\sum_{m=2}^n\left\lfloor\frac{n}{m}\right\rfloor
     =n\log n+O(n)\qquad\text{as }n\to\infty.
\]

\begin{theorem}\label{thm:bifurcation}
Let $n\ge3$. There exist at least $N_n$ distinct real-analytic branches of pairs $(p,\Omega)$ bifurcating from $(p_3,B)$, where $B$ is a ball in $\R^n$. For each such pair, $\Omega$ is a bounded uniformly convex domain with $C^\infty$ boundary. If $u$ is its $p$-torsion function, then $(M-u)^{1/q}$ is convex in $\Omega$. Apart from $B$, none of these domains has a centre of symmetry.

If $3\le n\le13$, all $N_n$ branches constructed here bifurcate towards $p>p_3$. If $n\ge14$, some bifurcate towards $p<p_3$ and others towards $p>p_3$.

For each $p\ne p_3$ sufficiently close to $p_3$, the branches on the corresponding side of $p_3$ give pairwise nonsimilar domains.
\end{theorem}

Theorem~\ref{thm:branches} gives the number of these branches on each side of $p_3$.

For $3\le n\le13$ we can exclude bifurcation towards $p<p_3$ without imposing any symmetry. In fact, we have the following result, where $d_H$ denotes the Hausdorff distance.

\begin{theorem}\label{thm:localball}
Let $3\le n\le13$. There exist $\varepsilon>0$ and $\delta>0$, depending only on $n$, with the following property. Let $\Omega\subset\R^n$ be a bounded convex domain with $p$-torsion function $u$. Suppose that
\[
 d_H\big(\overline\Omega,\overline{B_R(a)}\big)<\delta R
\]
for some $a\in\R^n$ and $R>0$. If $p_3-\varepsilon<p\le p_3$ and $(M-u)^{1/q}$ is convex in $\Omega$, then $\Omega$ is a ball.
\end{theorem}

The conclusion holds even at $p=p_3$ and requires no smoothness of $\partial\Omega$. For $3\le n\le13$ and $p>p_3$ sufficiently close to $p_3$, Theorem~\ref{thm:bifurcation} gives at least $N_n$ pairwise nonsimilar domains in the same neighbourhood of the ball. The dimension bound in Theorem~\ref{thm:localball} is sharp for the stated one-sided interval. In dimension $14$, for instance, four of the $28$ branches bifurcate towards $p<p_3$ and the other $24$ towards $p>p_3$. For $n\ge14$ the branches with $p<p_3$ alone do not decide whether rigidity holds at $p=p_3$.

We also obtain
\[
 \max\{\delta_n,\eta_n^+\}\le 1+\frac3n\qquad(n\ge3),
\]
with strict inequality for $n\ge14$. Indeed, by Proposition~\ref{prop:reduction}, each nontrivial domain in Theorem~\ref{thm:bifurcation} gives a nonradial solution of \eqref{eq:homeq} which is positive off the origin. Such examples occur arbitrarily close to $p_3$, and $p_3-2=1+3/n$. For $n\ge14$ we may choose $2<p<p_3$.

In Section~\ref{sec:reduction} we complete the comparison argument of Section~\ref{subsec:comparison}. In Section~\ref{sec:prelim} we establish a weighted estimate to deal with the zeros of the gradient. We use it twice in Section~\ref{sec:Astar}, where we prove Theorem~\ref{thm:classification} by contradiction. As $p$ tends to $2$, a first normalization gives a quadratic form $Q_B$ in the limit. The limiting equation determines only the trace of $B$. By testing with a suitable quadratic spherical harmonic before passing to the limit, we obtain equality in the Cauchy--Schwarz inequality. Thus all the nonzero eigenvalues of $B$ coincide. We then subtract the corresponding solution $V_{p,k}$ and apply a similar argument to the normalized difference.

In Section~\ref{sec:plane}, for $n=2$ and $p\ne2$, we consider the function $P\coloneqq qv-|Dv|^p$. If $P\equiv0$, we obtain $V_{p,1}$ up to a rotation. Otherwise $P$ has a constant sign. The gradient map is one-to-one if $P>0$ and covers the punctured plane twice if $P<0$. In both cases the change of variables $y=Dv(x)$ leads to the equation $b''+b=b^{1-2p}$. The results of B.~Andrews \cite{Andrews} on the period of its nonconstant positive solutions yield the exponents $9/8$ and $9/2$.

Finally, in Section~\ref{sec:bifurcation} we reduce the equation on the sphere to the space of cubic spherical harmonics. To construct the branches we choose symmetries for which the invariant cubic harmonics form a one-dimensional space. Along each branch the exponent has the form $p(s)=p_3+\kappa s^2+O(s^4)$. The sign of $\kappa$ determines the direction of bifurcation. To prove Theorem~\ref{thm:localball} we use the formula for $\kappa$ to derive an estimate valid for every cubic spherical harmonic. To pass from Hausdorff distance to an estimate for the gradient, we compare the gauge of the domain with those of two concentric balls. Some of the calculations are given in the appendix.

\section{A characterization in terms of homogeneous solutions}\label{sec:reduction}

Let $K$ be a bounded convex domain in $\R^n$ containing the origin. Its gauge $\rho_K(x)\coloneqq\inf\{\lambda>0:x\in\lambda K\}$ is convex, positively homogeneous of degree one and positive off the origin. Moreover, $K=\{\rho_K<1\}$ and, if $B_r(0)\subset K$, then $|\rho_K(x)-\rho_K(y)|\le |x-y|/r$.

\begin{proposition}\label{prop:reduction}
Let $1<p<\infty$ and $n\ge2$.
\begin{enumerate}
\item[\textup{(a)}] Let $u$ be the $p$-torsion function of a bounded convex domain $\Omega\subset\R^n$ and put $M\coloneqq\esssup_\Omega u$. If $(M-u)^{1/q}$ is convex in $\Omega$, then $u$ has a continuous representative on $\overline\Omega$ which vanishes on $\partial\Omega$ and attains its maximum at a unique point $x_0\in\Omega$. If $K\coloneqq(qM)^{-1/q}(\Omega-x_0)$ and $v\coloneqq\rho_K^q/q$, then
\[
 \Delta_pv=1\quad\text{in }\R^n,\qquad u(x)=M-v(x-x_0)\quad\text{for }x\in\Omega.
\]
\item[\textup{(b)}] Conversely, let $K$ be a bounded convex domain in $\R^n$ containing the origin. If $v=\rho_K^q/q$ satisfies $\Delta_pv=1$ in $\R^n$, then the $p$-torsion function of $K$ is $u=1/q-v$. Its maximum $M=1/q$ is attained only at the origin and $(M-u)^{1/q}=q^{-1/q}\rho_K$ is convex in $K$.
\end{enumerate}
\end{proposition}

\begin{proof}
(a) We first show that $u$ is bounded and tends to zero at every boundary point. Testing the equation with $u^-\coloneqq\max(-u,0)$ gives $\int_\Omega |Du^-|^p\,dx=-\int_\Omega u^-\,dx$, so that $u\ge0$.

Let $x_1\in\partial\Omega$ and let $\nu$ be the inner unit normal to a supporting hyperplane at $x_1$. For $R>\operatorname{diam}\Omega$, we put
\[
 d(x)\coloneqq (x-x_1)\cdot\nu,\qquad
 w(x)\coloneqq \frac{R^q-(R-d(x))^q}{q}.
\]
Since $\F_p(Dw)=(R-d)\nu$, we have $-\Delta_p w=1$ in $\Omega$. Also $w\ge0$ on $\overline\Omega$, so $(u-w)^+\in W^{1,p}_0(\Omega)$, as is seen by approximating $u$ by functions in $C_c^\infty(\Omega)$. Using $(u-w)^+$ as a test function in both equations and taking into account the strict monotonicity of $\F_p$, we obtain
\[
 0\le u(x)\le w(x)\le R^{q-1}d(x)\le R^{q-1}|x-x_1|\quad\text{a.e. in }\Omega.
\]
In particular $M<\infty$.

By assumption there exists a nonnegative convex function $\phi$ which coincides almost everywhere with $(M-u)^{1/q}$. We take $M-\phi^q$ as the continuous representative of $u$ in $\Omega$. The above inequalities now hold everywhere in $\Omega$ for each choice of $x_1$. It follows that $u$ extends continuously by zero to $\partial\Omega$. Since $u\not\equiv0$, its maximum $M$ is attained at an interior point, which we take as the origin.

The function $v=M-u=\phi^q$ is convex, $v(0)=0$ and $v=M$ on $\partial\Omega$. In particular $v(sy)\le sM<M$ for $y\in\partial\Omega$ and $0\le s<1$, so that $v<M$ in $\Omega$. Fix $0<t<1$. Since $t\overline\Omega\subset\Omega$, the function $v_t$ of \eqref{eq:rescalep} is defined on $\overline\Omega$. We have
\[
 \F_p(Dv_t(x))=t^{-1}\F_p(Dv(tx)),\qquad \Delta_p v_t=\Delta_p v=1
 \quad\text{in }\Omega,
\]
where the equation for $v_t$ follows by a change of variables in the weak formulation. Since $\phi(tx)\le t\phi(x)$, we have
\begin{equation}\label{eq:order}
 0\le v_t\le v\qquad\text{on }\overline\Omega.
\end{equation}

We shall prove that equality holds in \eqref{eq:order}. Fix $0<a<M$ and let
\[
 \Omega_a\coloneqq \{x\in\Omega:v(x)<a\}.
\]
This is a convex domain containing $0$, with $\overline{\Omega_a}\subset\Omega$. Moreover, $\partial\Omega_a=\{v=a\}$. Indeed, if $v(x)=a$, then $v(sx)\le sa<a$ for $0\le s<1$, and the reverse inclusion follows by continuity.

We first show that $v_t$ and $v$ agree at some point of $\partial\Omega_a$. If $v_t<v$ everywhere on $\partial\Omega_a$, we could choose $\delta>0$ such that $v_t+\delta<v$ on $\partial\Omega_a$. The restriction of $(v_t+\delta-v)^+$ to $\Omega_a$ would then have compact support in $\Omega_a$. Testing both equations with this function as above would give $v_t+\delta\le v$ in $\Omega_a$, which is impossible at $0$. 

Let $x_*\in\partial\Omega_a$ be any point where $v_t(x_*)=v(x_*)$. Choose a ball $B\subset\Omega$ centred at $x_*$ in which both functions exceed $a/2$ and are Lipschitz with a common constant $L$. By convexity and the fact that both functions vanish at $0$,
\[
 x\cdot Dv(x)\ge v(x),\qquad x\cdot Dv_t(x)\ge v_t(x)
 \quad\text{a.e. in } B.
\]
Thus $x\cdot\xi\ge a/2$ for every $\xi$ on the segment joining $Dv(x)$ and $Dv_t(x)$. In particular,
\[
 \frac{a}{2\sup_B |x|}\le|\xi|\le L\quad\text{for a.e. }x\in B.
\]
It follows that the matrix $A$ of \eqref{eq:lineardiff} is bounded and uniformly positive definite in $B$. Thus $v_t-v$ is a nonpositive weak solution of the linear equation \eqref{eq:lineardiff}, with maximum zero at $x_*$. By continuity its essential supremum on every smaller concentric ball is zero. The strong maximum principle \cite[Theorem~8.19]{GT} gives $v_t=v$ in $B$.

The set of points of contact is therefore nonempty, relatively open and closed in $\partial\Omega_a$. Since $\partial\Omega_a$ is the continuous image of $\Sph$ under $\theta\mapsto\theta/\rho_{\Omega_a}(\theta)$, it is connected for $n\ge2$. Thus $v_t=v$ on $\{v=a\}$ for every $0<a<M$. On $\{v=0\}$ this follows from \eqref{eq:order}.

By continuity we now have $v(ty)=t^qv(y)$ for $y\in\overline\Omega$ and $0<t<1$. For $x\in\Omega\setminus\{0\}$, taking $t=\rho_\Omega(x)$ and $y=x/t\in\partial\Omega$, we obtain
\[
 v(x)=M\rho_\Omega(x)^q,\qquad u(x)=M\big(1-\rho_\Omega(x)^q\big).
\]
This also holds at $0$, the only point where $\rho_\Omega$ vanishes. Thus $u$ attains its maximum only at $0$.

Since $K=(qM)^{-1/q}\Omega$, we have $M\rho_\Omega^q=\rho_K^q/q$. This formula extends $v$ to a convex, locally Lipschitz, $q$-homogeneous function on $\R^n$, positive off the origin. For $\lambda>1$ we have $v(x)=\lambda^qv(x/\lambda)$ in $\lambda\Omega$. The same change of variables as for $v_t$ gives $\Delta_pv=1$ in $\lambda\Omega$ and hence in $\R^n$.

(b) Since $u=1/q-v$ is Lipschitz on $\overline K$ and vanishes on $\partial K$, it belongs to $W^{1,p}_0(K)$. Clearly $-\Delta_pu=1$ in $K$, so $u$ is the $p$-torsion function of $K$. Its maximum $M=1/q$ is attained only at $0$ and $(M-u)^{1/q}=q^{-1/q}\rho_K$ is convex.
\end{proof}

Proposition~\ref{prop:reduction}(a) also shows that the exponent $1/q$ is optimal. Put $v=M-u$. If $v^\vartheta$ were convex for some $0<\vartheta<1/q$, then $v^{1/q}=(v^\vartheta)^{1/(q\vartheta)}$ would also be convex. Taking the maximum point of $u$ as the origin, we would have
\[
 v^\vartheta(tx)=t^{q\vartheta}v^\vartheta(x)>t v^\vartheta(x)
 \qquad (x\in\Omega\setminus\{0\},\ 0<t<1),
\]
contrary to convexity since $v(0)=0$.

Under the assumptions of Proposition~\ref{prop:reduction}(a), put $D_c\coloneqq\{u>c\}$, $0<c<M$. By homogeneity, $|D_c|=|\Omega|(1-c/M)^{n/q}$. When $n=p=2$, Euler's identity gives $(x-x_0)\cdot Du=-2(M-c)$ on $\{u=c\}$. Thus every such $c$ is a regular value and, by the divergence theorem,
\[
 \int_{\partial D_c}\frac{ds}{|Du|}
 =\frac{1}{2(M-c)}\int_{\partial D_c}(x-x_0)\cdot\nu\,ds
 =\frac{|D_c|}{M-c}=\frac{|\Omega|}{M},
\]
where $\nu$ is the outer unit normal to $\partial D_c$. This is precisely the hypothesis of \cite[Theorem~1.1]{LWXZ}.

\begin{proof}[Proof of Theorem~\ref{thm:ball}, assuming Theorem~\ref{thm:positive}]
Let $K$ and $v$ be as in Proposition~\ref{prop:reduction}(a). Then $v$ is a $q$-homogeneous solution of $\Delta_pv=1$ in $\R^n$, positive off the origin. By Theorem~\ref{thm:positive} and continuity, $v=V_{p,k}\circ R$ everywhere for some $k$ and some $R\in O(n)$. Since $V_{p,k}$ vanishes on a subspace of dimension $n-k$, we must have $k=n$. Thus $\rho_K(x)=(qV_{p,n}(x))^{1/q}=n^{-1/p}|x|$, so $K$ and therefore $\Omega$ are balls.
\end{proof}

\section{Preliminary results}\label{sec:prelim}

\subsection{Integral identities on the sphere}
We denote by $\E f$ the mean of $f$ over the unit sphere $\Sph$ and by $\|\cdot\|_r$ the norm in $L^r(\Sph)$ with respect to normalized surface measure. Thus $\|f\|_r^r=\E|f|^r$ for $1\le r<\infty$. We use $\gS$ and $\lS$ for the spherical gradient and the Laplace--Beltrami operator, and $D$ and $D^2$ for the Euclidean gradient and Hessian.

For $\ell\ge0$ let $\HH_\ell$ be the space of spherical harmonics of degree $\ell$, so that $-\lS Y=\lambda_\ell Y$ for $Y\in\HH_\ell$, where $\lambda_\ell\coloneqq\ell(\ell+n-2)$. In particular $\HH_2=\{\theta\mapsto\theta^TC\theta:\ C=C^T,\ \tr C=0\}$ and $\lambda_2=2n$. We shall use the same letter for a homogeneous function and its restriction to $\Sph$. For Sobolev functions this convention is justified by the following lemma.

\begin{lemma}\label{lem:homog}
Let $f\in W^{1,p}_{\loc}(\R^n\setminus\{0\})$ be homogeneous of degree $q$. Then there is $g\in W^{1,p}(\Sph)$ such that $f(x)=|x|^qg(x/|x|)$ for almost every $x$, and
\begin{equation}\label{eq:gradhom}
 Df(r\theta)=r^{q-1}\big(q\,g(\theta)\theta+\gS g(\theta)\big)\qquad\text{for a.e. } r>0,\ \theta\in\Sph .
\end{equation}
Moreover $f\in W^{1,p}_{\loc}(\R^n)$, and \eqref{eq:gradhom} is its weak gradient on $\R^n$.
\end{lemma}

\begin{proof}
Put $F(r,\theta)\coloneqq r^{-q}f(r\theta)$. For every $t>0$ we have $F(tr,\theta)=F(r,\theta)$ for almost every $(r,\theta)$. By Fubini's theorem and the change of variables $s=tr$, we obtain
\[
 F(s,\theta)=F(r,\theta)\qquad\text{for a.e. }(s,r,\theta).
\]
Since $F\in W^{1,p}((1,2)\times\Sph)$, we may choose $s\in(1,2)$ such that $g\coloneqq F(s,\cdot)\in W^{1,p}(\Sph)$ and $F(r,\theta)=g(\theta)$ almost everywhere. Differentiating $f(r\theta)=r^qg(\theta)$ gives \eqref{eq:gradhom} away from the origin.

By polar integration, $f$ and the right-hand side of \eqref{eq:gradhom} belong to $L^p_{\loc}(\R^n)$. To verify the formula at the origin, take a smooth cutoff $\chi_a$ equal to zero on $B_a$ and to one outside $B_{2a}$, with $|D\chi_a|\le C/a$. Testing with $\chi_a\varphi$, $\varphi\in C_c^\infty(\R^n)$, and letting $a\to0$, we need only observe that
\[
 \int_{B_{2a}} |f|\,|D\chi_a|\,dx\le \frac{C}{a}\int_{B_{2a}}|f|\,dx=O(a^{n+q-1}).
\]
\end{proof}

If $v$ is homogeneous of degree $q$, then $\F_p(Dv)$ is homogeneous of degree one, since $(q-1)(p-1)=1$. To write the weak equation on the sphere, we put
\[
 \PY(V)\coloneqq \E\big[(nY\theta-\gS Y)\cdot V\big],
\]
for $Y\in C^\infty(\Sph)$ and $V\in L^1(\Sph;\R^n)$, and extend $V$ to $\R^n\setminus\{0\}$ by $\tilde V(r\theta)\coloneqq rV(\theta)$.

\begin{lemma}\label{lem:testing}
\begin{enumerate}
\item[\textup{(a)}] Let $V\in L^1(\Sph;\R^n)$ and suppose that $\diver\tilde V=f(x/|x|)$ in $\mathcal D'(\R^n\setminus\{0\})$ for some $f\in L^1(\Sph)$. Then $\PY(V)=\E[Yf]$ for every $Y\in C^\infty(\Sph)$, and $\diver\tilde V=f(x/|x|)$ in $\mathcal D'(\R^n)$.
\item[\textup{(b)}] If, in addition, $V\in L^{q}(\Sph;\R^n)$ and $f\equiv h$ is constant, then $\PY(V)=h\,\E Y$ for every $Y\in W^{1,p}(\Sph)$.
\item[\textup{(c)}] Let $a\in\R$, $\varphi\in W^{1,1}(\Sph)$ and $\Phi_a\coloneqq a\varphi\theta+\gS\varphi$, which is the restriction of $D(|x|^a\varphi)$ to $\Sph$. Then $\PY(\Phi_a)=n(a-2)\,\E[Y\varphi]$ for every $Y\in\HH_2$.
\item[\textup{(d)}] Let $v\in W^{1,p}_{\loc}(\R^n)$ be homogeneous of degree $q$ with $\Delta_pv=h$ in $\R^n$ for some constant $h$. Then $\F_p(Dv)\in L^q(\Sph)$ and
\begin{equation}\label{eq:energy}
 \E|Dv|^p=(n+q)\,\E\big[v\,\theta\cdot\F_p(Dv)\big]-h\,\E v .
\end{equation}
\end{enumerate}
\end{lemma}

\begin{proof}
(a) Let $\psi(x)\coloneqq \chi(r)Y(\theta)$, where $r=|x|$, $\theta=x/r$ and $\chi\in C^\infty_c(0,\infty)$. Since $D\psi=\chi'Y\theta+r^{-1}\chi\gS Y$, we have
\begin{align*}
 \frac1{|\Sph|}\int_{\R^n}\tilde V\cdot D\psi\,dx
 &=\E[Y\theta\cdot V]\int_0^\infty r^n\chi'\,dr
   +\E[\gS Y\cdot V]\int_0^\infty r^{n-1}\chi\,dr\\
 &=-\PY(V)\int_0^\infty r^{n-1}\chi\,dr .
\end{align*}
Choosing $\chi$ with $\int_0^\infty r^{n-1}\chi\,dr=1$, the equation for $\tilde V$ gives $\PY(V)=\E[Yf]$. The cutoff argument of Lemma~\ref{lem:homog} applies at the origin since $\int_{B_{2a}}|\tilde V|\,dx=O(a^{n+1})$ and $\int_{B_{2a}}|f(x/|x|)|\,dx=O(a^n)$.

(b) Both sides are continuous on $W^{1,p}(\Sph)$ by H\"older's inequality, and smooth functions are dense.

(c) Integrating by parts on the sphere and using $-\lS Y=2nY$, we obtain
\[
 \PY(\Phi_a)=na\,\E[Y\varphi]-\E[\gS Y\cdot\gS\varphi]
 =n(a-2)\,\E[Y\varphi].
\]

(d) The flux $\F_p(Dv)$ is homogeneous of degree $(q-1)(p-1)=1$, and $|\F_p(Dv)|^q=|Dv|^p$ is integrable on $\Sph$ by Lemma~\ref{lem:homog}. Apply (b) with $V=\F_p(Dv)$ and $Y=v$. By \eqref{eq:gradhom}, $\gS v=Dv-qv\theta$, so $(nv\theta-\gS v)\cdot V=(n+q)v\,\theta\cdot V-|Dv|^p$.
\end{proof}

Notice that in (c) we extend $\Phi_q$ by $r\Phi_q(\theta)$, whereas the gradient of $v(r\theta)=r^q\varphi(\theta)$ is $r^{q-1}\Phi_q(\theta)$. This explains why the factor in (c) is $n(q-2)$ and not $(q+n)(q-2)$, as one would obtain by testing $\Delta v$ against $Y$ on the sphere.

\subsection{A weighted estimate}
In Section~\ref{sec:Astar} we shall compare two solutions for $p$ close to $2$. The matrix in \eqref{eq:lineardiff} need not be uniformly elliptic near the zeros of the gradients. To estimate the difference of the gradients in $L^\sigma(\Sph)$, it will suffice to bound the inverse matrix in $L^n(\Sph)$.

We choose
\[
 \sigma\coloneqq \frac{2n}{n+1},\qquad \sigma'\coloneqq \frac{2n}{n-1},\qquad \gamma\coloneqq \frac1{8n}.
\]
We have $1/\sigma+1/\sigma'=1$, $\sigma/(2-\sigma)=n$ and $1/\sigma-1/\sigma'=1/n<1/(n-1)$. Thus $W^{1,\sigma}(\Sph)$ is compactly embedded in $L^{\sigma'}(\Sph)$ by the Rellich--Kondrachov theorem. For $n=2$ we even have compactness in $C^0(S^1)$. We put $\varepsilon\coloneqq p-2$ and assume that
\begin{equation}\label{eq:standing}
 0<|\varepsilon|\le\gamma/2.
\end{equation}
Then $\sigma(1+\gamma)<p<\sigma'$ and $q\le3$. By the mean value theorem and \eqref{eq:standing}, for $t>0$,
\[
 \Big|\frac{t^\varepsilon-1}{\varepsilon}\Big|\le|\log t|\,\max\big(t^{\gamma/2},t^{-\gamma/2}\big)\le\frac{2}{e\gamma}\big(t^\gamma+t^{-\gamma}\big).
\]
We interpret $(|\xi|^\varepsilon-1)\xi$ as zero at $\xi=0$, its continuous extension even when $\varepsilon<0$. It follows that
\begin{equation}\label{eq:fluxest}
 \big|\F_{2+\varepsilon}(\xi)-\xi\big|\le C_n|\varepsilon|\big(1+|\xi|^{1+\gamma}\big)\qquad(\xi\in\R^n).
\end{equation}

Recall that $H_p(\xi)=|\xi|^p/p$, $DH_p=\F_p$ and
\[
 D^2H_p(\xi)=|\xi|^{p-2}(I+(p-2)\hat\xi\otimes\hat\xi),\qquad \hat\xi=\xi/|\xi|\quad(\xi\ne0).
\]

For the integral formula for $\F_p(\xi_1)-\F_p(\xi_0)$ along a segment, see P.~Lindqvist \cite[Chapter~12, formula~(IV)]{Lindqvist}. We shall need estimates uniform as $p\to2$.

\begin{lemma}\label{lem:segment}
Assume \eqref{eq:standing}. Let $\xi_0,\xi_1$ be measurable vector fields on $\Sph$ with $c_0|\theta_1|^2\le|\xi_0|\le C_0$ and $\|\xi_1\|_p\le C_0$, where $c_0>0$. Put $\zeta(t)\coloneqq (1-t)\xi_0+t\xi_1$,
\[
 A\coloneqq \int_0^1D^2H_p(\zeta(t))\,dt,\qquad \varpi\coloneqq 1+|\theta_1|^{-2\gamma}+|\xi_1|^\gamma .
\]
Then $A(\xi_1-\xi_0)=\F_p(\xi_1)-\F_p(\xi_0)$ almost everywhere, and
\begin{equation}\label{eq:weight}
 \|\varpi\|_{3n}\le C,\qquad c\,\varpi^{-1}I\le A\le C\varpi I,\qquad |A-I|\le C|\varepsilon|\,\varpi,
\end{equation}
where $c,C>0$ depend only on $n,c_0,C_0$. Consequently, for every measurable vector field $z$ on $\Sph$,
\begin{equation}\label{eq:coercive}
 \|z\|_\sigma^2\le\|\varpi\|_n\,\E\big[\varpi^{-1}|z|^2\big]\le C\,\E[z\cdot Az].
\end{equation}
\end{lemma}

\begin{proof}
For almost every $\theta$, $\xi_0\ne0$ and the segment $\zeta$ meets the origin at most once. If it does so at $t_0$, then $|\zeta(t)|=|\xi_1-\xi_0|\,|t-t_0|$. Since $|D^2H_p(\xi)|\le C|\xi|^{p-2}$ and $p-2>-1$, the derivative of $\F_p(\zeta(t))$ is integrable. Integrating on either side of $t_0$ and using continuity at $t_0$ proves the first assertion. If the segment does not meet the origin, the assertion is immediate.

For $0<\gamma<1$, $\xi_0\neq0$ and any $d\in\R^n$ we claim
\begin{equation}\label{eq:segint}
 \int_0^1|\xi_0+td|^{-\gamma}\,dt\le\frac{2^{1+\gamma}}{1-\gamma}\,|\xi_0|^{-\gamma}.
\end{equation}
If $|d|\le|\xi_0|/2$, the integrand is at most $(2/|\xi_0|)^\gamma$. Otherwise, projecting onto $d$ gives $|\xi_0+td|\ge|d|\,|t-t_1|\ge|\xi_0|\,|t-t_1|/2$ with $t_1=-\xi_0\cdot d/|d|^2$, and $\int_0^1|t-t_1|^{-\gamma}dt\le2/(1-\gamma)$. Also $\int_0^1|\zeta|^\gamma dt\le C_0^\gamma+|\xi_1|^\gamma$.

The formula for $D^2H_p$ and the estimate preceding \eqref{eq:fluxest} give, for $\xi\ne0$,
\[
 |\xi|^{\varepsilon}+|\xi|^{-\varepsilon}+\Big|\frac{D^2H_p(\xi)-I}{\varepsilon}\Big|\le C_n\big(|\xi|^\gamma+|\xi|^{-\gamma}\big).
\]
Integrating along the segment and using \eqref{eq:segint} with $|\xi_0|^{-\gamma}\le c_0^{-\gamma}|\theta_1|^{-2\gamma}$ gives $A\le C\varpi I$ and $|A-I|\le C|\varepsilon|\varpi$. For the lower bound we use $D^2H_p(\xi)\ge\frac12|\xi|^\varepsilon I$ and the Cauchy--Schwarz inequality to obtain
\[
 A\ge\frac I2\int_0^1|\zeta|^\varepsilon\,dt
 \ge\frac I2\left(\int_0^1|\zeta|^{-\varepsilon}\,dt\right)^{-1}
 \ge c\,\varpi^{-1}I.
\]

Next, $6n\gamma=3/4<1$ and the density of $\theta_1$ on $[-1,1]$ is bounded near $0$, even for $n=2$. Also $3n\gamma=3/8<p$, so $\E|\xi_1|^{3n\gamma}\le C$. This gives $\|\varpi\|_{3n}\le C$.

Finally, we apply H\"older's inequality with exponents $2/\sigma$ and $2/(2-\sigma)$ to
\[
 |z|^\sigma=(\varpi^{-1}|z|^2)^{\sigma/2}\varpi^{\sigma/2}.
\]
Since $\sigma/(2-\sigma)=n$, this gives the first inequality in \eqref{eq:coercive}. The second follows from $A\ge c\varpi^{-1}I$ and $\|\varpi\|_n\le\|\varpi\|_{3n}$.
\end{proof}

\section{Homogeneous solutions near \texorpdfstring{$p=2$}{p=2}}\label{sec:Astar}

We prove Theorem~\ref{thm:classification} by contradiction. The limiting equation for a quadratic form $Q_B$ determines only the trace of $B$. Testing with $Y\in\HH_2$ allows us to divide by $p-2$ before passing to the limit. We shall use this argument twice. For $\tr B=0$ the first projection is related to that of S.-C.~Lee and T.~Lee \cite[Section~5]{LeeLee}. In the estimates, $C$ denotes a positive constant independent of $j$ which may vary from line to line.

\subsection{The first normalization}
Suppose that Theorem~\ref{thm:classification} fails in some dimension $n\ge2$. Passing to a subsequence, we may choose $h_*\in\{0,1\}$, exponents $p_j\to2$ satisfying \eqref{eq:standing} and $q_j$-homogeneous solutions $v_j\in W^{1,p_j}_{\loc}(\R^n)$ of
\[
 \Delta_{p_j}v_j=h_*\quad\text{in }\R^n,\qquad q_j\coloneqq \frac{p_j}{p_j-1}.
\]
If $h_*=0$, we choose $v_j\not\equiv0$. If $h_*=1$, we choose $v_j$ different from every $V_{p_j,k}\circ R$, $1\le k\le n$, $R\in O(n)$.

By Lemma~\ref{lem:homog}, $v_j$ belongs to $W^{1,p_j}(\Sph)\subset L^{\sigma'}(\Sph)$. Let
\[
 f_j\coloneqq \frac{v_j}{h_*+\|v_j\|_{\sigma'}},\qquad
 a_j\coloneqq \frac{h_*}{h_*+\|v_j\|_{\sigma'}},\qquad h_j\coloneqq a_j^{p_j-1}.
\]
Since $h_*$ is either $0$ or $1$, we have
\[
 \Delta_{p_j} f_j=h_j,\qquad \|f_j\|_{\sigma'}=1-a_j.
\]
We may assume that $a_j\to h\in[0,1]$. Then $h_j\to h$ as well. If $h_*=1$ and $\|v_j\|_{\sigma'}\to\infty$, we have $h=0$.

After an orthogonal change of variables, possibly depending on $j$, we may also assume that the matrix $\E[f_j\theta\theta^T]$ is diagonal with nonincreasing diagonal entries. This choice will be important when we subtract $V_{p_j,k}$ from $v_j$, since it will exclude the quadratic forms arising from rotations (Remark~\ref{rem:rotations}).

\begin{proposition}\label{prop:compact}
After passing to a subsequence, $f_j\to Q_B$ in $L^{\sigma'}(\Sph)$ and $Df_j\to B\theta$ in $L^\sigma(\Sph)$ and almost everywhere, where
\[
 B=\diag(b_1,\dots,b_n),\qquad b_1\ge\dots\ge b_n,\qquad \tr B=h,\qquad B\neq0,\qquad b_1>0 .
\]
\end{proposition}

\begin{proof}
Put $X_j\coloneqq \|Df_j\|_{p_j}$ and $F_j\coloneqq \F_{p_j}(Df_j)$, so that $\|F_j\|_{q_j}=X_j^{p_j-1}$. By \eqref{eq:energy} and H\"older's inequality, using $\|f_j\|_1\le\|f_j\|_{p_j}\le\|f_j\|_{\sigma'}\le1$ (as $p_j<\sigma'$),
\[
 X_j^{p_j}\le(n+q_j)\,\|f_j\|_{p_j}X_j^{p_j-1}+h_j\|f_j\|_1\le(n+3)X_j^{p_j-1}+1 .
\]
It follows that $X_j\le n+4$. Since $\gS f_j=Df_j-q_j f_j\theta$, the sequence $(f_j)$ is bounded in $W^{1,\sigma}(\Sph)$. By compactness, along a subsequence,
\[
 f_j\to f\quad\text{in }L^{\sigma'},\qquad
 Df_j\rightharpoonup 2f\theta+\gS f\quad\text{in } L^\sigma .
\]

Since $\sigma(1+\gamma)<p_j$, \eqref{eq:fluxest} gives $\|F_j-Df_j\|_\sigma\le C|\varepsilon_j|(1+X_j^{1+\gamma})\to0$, where $\varepsilon_j\coloneqq p_j-2$. It follows that $F_j\rightharpoonup2f\theta+\gS f$.

By Lemma~\ref{lem:testing}(a), $\PY(F_j)=h_j\E Y$ for $Y\in C^\infty(\Sph)$. In the limit,
\[
 h\,\E Y=\E\big[(nY\theta-\gS Y)\cdot(2f\theta+\gS f)\big]=\E\big[f(\lS Y+2nY)\big],
\]
so $(\lS+2n)f=h$ in the sense of distributions. Consequently $f-h/(2n)\in\HH_2$, that is, $f=Q_B$ on $\Sph$ for a symmetric matrix $B$ with $\tr B=h$. From $\E[\theta_i\theta_j\theta_k\theta_l]=(\delta_{ij}\delta_{kl}+\delta_{ik}\delta_{jl}+\delta_{il}\delta_{jk})/(n(n+2))$ we get
\begin{equation}\label{eq:secondmoments}
 \E[Q_B\,\theta\theta^T]=\frac{hI+2B}{2n(n+2)},
\end{equation}
which is diagonal with nonincreasing entries, being the limit of the matrices $\E[f_j\theta\theta^T]$. Since $\tr B=h$ and $\|Q_B\|_{\sigma'}=1-h$, $B$ cannot vanish. In particular $b_1>0$, since $\tr B\ge0$.

To prove strong convergence, we subtract the equations for $f_j$ and $Q_B$ on the sphere and use $f_j-Q_B\in W^{1,p_j}(\Sph)$ as a test function in both equations. Since $\gS(f_j-Q_B)=Df_j-B\theta-(q_j f_j-2Q_B)\theta$, Lemma~\ref{lem:testing}(b) gives
\begin{align*}
 \E[(Df_j-B\theta)\cdot(F_j-B\theta)]
 &=\E\big[((n+q_j)f_j-(n+2)Q_B)\,\theta\cdot(F_j-B\theta)\big]\\
 &\quad -(h_j-h)\E[f_j-Q_B].
\end{align*}
The right-hand side tends to zero since $f_j\to Q_B$ in $L^{\sigma'}$ and $(F_j)$ is bounded in $L^\sigma$. As $\F_{p_j}(B\theta)\to B\theta$ uniformly and $(Df_j)$ is bounded in $L^\sigma$, we also have
\[
 \E\big[(Df_j-B\theta)\cdot(F_j-\F_{p_j}(B\theta))\big]\to0.
\]
We apply Lemma~\ref{lem:segment} with $\xi_0=B\theta$ and $\xi_1=Df_j$. Indeed, $|B\theta|\ge b_1|\theta_1|\ge b_1|\theta_1|^2$ and $X_j\le n+4$. With $z=Df_j-B\theta$, the expression above equals $\E[z\cdot A_jz]$ for the corresponding matrix $A_j$, and \eqref{eq:coercive} gives $\|Df_j-B\theta\|_\sigma\to0$. A further subsequence converges almost everywhere.
\end{proof}

\subsection{Determination of the limiting matrix}
\begin{lemma}\label{lem:firstproj}
The matrix $B$ of Proposition~\ref{prop:compact} satisfies
\begin{equation}\label{eq:firstproj}
 n\,\E[YQ_B]=\PY\big(\log|B\theta|\,B\theta\big)\qquad\text{for every }Y\in\HH_2 .
\end{equation}
\end{lemma}

\begin{proof}
Let $Y\in\HH_2$ and recall that $F_j=\F_{p_j}(Df_j)$. Since $\E Y=0$, parts (a) and (c) of Lemma~\ref{lem:testing} give
\[
 0=\PY(F_j)=n(q_j-2)\E[Yf_j]+\PY(F_j-Df_j).
\]
Using $q_j-2=-\varepsilon_j/(p_j-1)$, we obtain
\[
 \frac{n}{p_j-1}\E[Yf_j]=\PY\Big(\frac{F_j-Df_j}{\varepsilon_j}\Big).
\]
By Proposition~\ref{prop:compact}, $Df_j\to B\theta\ne0$ almost everywhere. Consequently,
\[
 \frac{F_j-Df_j}{\varepsilon_j}
 =\frac{|Df_j|^{\varepsilon_j}-1}{\varepsilon_j}\,Df_j
 \longrightarrow \log|B\theta|\,B\theta\quad\text{a.e. on }\Sph,
\]
where the product is taken to be zero if $Df_j=0$. By \eqref{eq:fluxest} and the uniform bound on $\|Df_j\|_{p_j}$, the quotients are bounded in $L^\sigma$. Since $\sigma>1$, Vitali's theorem gives convergence in $L^1$, which proves \eqref{eq:firstproj}.
\end{proof}

To remove the logarithm in \eqref{eq:firstproj}, we shall integrate by parts on the sphere. We give the identity in a slightly more general form, since we shall need it again. For a diagonal matrix $U$ put
\[
 R_U(\theta)\coloneqq \theta^TU\theta=2Q_U(\theta),\qquad
 Y_U\coloneqq R_U-\frac{\tr U}{n}\in\HH_2 .
\]
By \eqref{eq:secondmoments}, for any two diagonal matrices $C,U$,
\begin{equation}\label{eq:moment}
 n\,\E[Y_U Q_C]+\E[R_U R_C]
 =\frac{n+2}{2}\,\E[R_U R_C]-\frac{\tr U\,\tr C}{2n}
 =\frac{\tr(UC)}{n}.
\end{equation}

\begin{lemma}\label{lem:projection}
Let $A,C,U$ be diagonal matrices, with $A\ne0$. Then
\begin{equation}\label{eq:logtest}
 n\,\E[Y_U Q_C]-\mathcal P_{Y_U}\big(\log|A\theta|\,C\theta\big)
 =\frac{\tr(UC)}{n}
 -\E\left[R_C\,\frac{A\theta\cdot UA\theta}{|A\theta|^2}\right].
\end{equation}
\end{lemma}

\begin{proof}
Let $f$ be smooth on $\Sph$. Since $2Q_C\theta+\gS Q_C=C\theta$, Lemma~\ref{lem:testing}(c) with $a=2$ and $\varphi=fQ_C$ gives
\[
 0=\mathcal P_{Y_U}(fC\theta+Q_C\gS f),\qquad
 \mathcal P_{Y_U}(fC\theta)=\E[R_C\,U\theta\cdot\gS f].
\]
In fact, $\gS Y_U=2(U\theta-R_U\theta)$. Taking
$f=\frac12\log(|A\theta|^2+t)$, $0<t\le1$, we get
\[
 U\theta\cdot\gS f
 =\frac{A\theta\cdot UA\theta-|A\theta|^2R_U}{|A\theta|^2+t}.
\]
The right-hand side is bounded by $2\|U\|$, independently of $t$. Moreover, choosing $i$ with $A_{ii}\ne0$ we have $|f|\le c_A+|\log|\theta_i||$, which is integrable. Letting $t$ tend to zero, we obtain \eqref{eq:logtest} by dominated convergence and \eqref{eq:moment}.
\end{proof}

\begin{proposition}\label{prop:cylinder}
Let $B=\diag(b_1,\dots,b_n)\ne0$, $b_1\ge\dots\ge b_n$, with $h=\tr B\ge0$. If \eqref{eq:firstproj} holds, then $h>0$ and $B=(h/k)\diag(I_k,0)$ for some $1\le k\le n$.
\end{proposition}

\begin{proof}
Let $k$ be the rank of $B$ and $\Pi$ the orthogonal projection onto its range. We choose $U$ so that $UB=\Pi$, taking $U_{ii}=1/b_i$ if $b_i\ne0$ and $U_{ii}=0$ otherwise. Then $\tr(UB)=k$ and $R_B=B\theta\cdot\Pi\theta$. Inserting $A=C=B$ in \eqref{eq:logtest} and using \eqref{eq:firstproj}, we obtain
\[
 \frac{k}{n}=\E\left[\frac{(B\theta\cdot\Pi\theta)^2}{|B\theta|^2}\right]
 \le\E|\Pi\theta|^2=\frac{k}{n}.
\]
Equality in the Cauchy--Schwarz inequality implies that $B\theta$ and $\Pi\theta$ are parallel for almost every $\theta$. Choosing one such $\theta$ with all its coordinates different from zero, we see that all the nonzero eigenvalues of $B$ are equal. Their common value is positive since $\tr B\ge0$.
\end{proof}

For $\tr B=0$, equations \eqref{eq:firstproj} and \eqref{eq:logtest} with $A=C=U=B$ give $\mu(B)=-1$ in the notation of S.-C.~Lee and T.~Lee \cite[Lemma~5.3]{LeeLee}. This is ruled out by \cite[Proposition~5.4]{LeeLee}. The choice $UB=\Pi$ above also classifies the possible matrices $B$ when $\tr B>0$.

\begin{proof}[Proof of assertion \textup{(ii)} of Theorem~\ref{thm:classification}]
If $h_*=0$, then $h=0$, which contradicts Proposition~\ref{prop:cylinder}.
\end{proof}

From now on $h_*=1$ and $h>0$. In particular $\|v_j\|_{\sigma'}$ is bounded, and in the coordinates chosen above
\begin{equation}\label{eq:Dvlimit}
 Dv_j=a_j^{-1}Df_j\to\frac{B\theta}{h}=\Big(\frac{\theta'}{k},0\Big)\quad\text{in }L^\sigma(\Sph)\text{ and a.e.},\qquad \sup_j\|Dv_j\|_{p_j}<\infty,
\end{equation}
where $\theta=(\theta',\theta'')\in\R^k\times\R^{n-k}$.

\subsection{The second normalization}
We must still rule out distinct solutions approaching the same quadratic form. For this purpose we compare $v_j$ with the corresponding solution at $p=p_j$.

Let $v_j^0\coloneqq V_{p_j,k}$ in the coordinates chosen before Proposition~\ref{prop:compact}. By \eqref{eq:Vpk}, $v_j^0\to|\theta'|^2/(2k)=Q_B/h$ uniformly on $\Sph$, while $v_j=f_j/a_j$ tends to the same limit in $L^{\sigma'}$. Since $v_j\ne v_j^0$, we may put
\[
 \delta_j\coloneqq\|v_j-v_j^0\|_{\sigma'}>0,\qquad
 w_j\coloneqq\frac{v_j-v_j^0}{\delta_j}.
\]
Thus $\delta_j\to0$ and $\|w_j\|_{\sigma'}=1$. Write $r=|\theta'|$.

On $\Sph$ for $r>0$ we have $Dv_j^0=(r/k)^{q_j-1}(\theta'/r,0)$. Let
\[
 A_j\coloneqq \int_0^1D^2H_{p_j}\big((1-t)Dv^0_j+tDv_j\big)\,dt,
\]
and let $\varpi_j$ be the corresponding weight of Lemma~\ref{lem:segment}.

\begin{lemma}\label{lem:wbound}
\begin{enumerate}
\item[\textup{(a)}] $A_jDw_j=\delta_j^{-1}\big(\F_{p_j}(Dv_j)-\F_{p_j}(Dv^0_j)\big)$ almost everywhere on $\Sph$. This field belongs to $L^{q_j}(\Sph)$, and its degree-one extension is divergence free in $\R^n$.
\item[\textup{(b)}] The matrices $\E[w_j\theta\theta^T]$ are diagonal.
\item[\textup{(c)}] The sequence $(w_j)$ is bounded in $W^{1,\sigma}(\Sph)$.
\end{enumerate}
\end{lemma}

\begin{proof}
(a) By \eqref{eq:Dvlimit}, $\|Dv_j\|_{p_j}$ is bounded. Moreover,
\[
 n^{-2}|\theta_1|^2\le (r/k)^2\le |Dv_j^0|=(r/k)^{q_j-1}\le1,
\]
since $q_j\le3$. We may therefore apply Lemma~\ref{lem:segment} with $\xi_0=Dv_j^0$ and $\xi_1=Dv_j$. Both fluxes are homogeneous of degree one and have divergence one.

(b) The matrix $\E[v_j\theta\theta^T]$ is diagonal by our choice of coordinates, and $\E[v^0_j\theta\theta^T]$ is diagonal because $v_j^0$ is invariant under each reflection $\theta_i\mapsto-\theta_i$.

(c) By (a) and H\"older's inequality, $E_j\coloneqq\E[Dw_j\cdot A_jDw_j]$ is finite for each $j$. To estimate it independently of $j$, we apply Lemma~\ref{lem:testing}(b) with $V=A_jDw_j$ and $Y=w_j$. Since $\gS w_j=Dw_j-q_jw_j\theta$, we obtain
\[
 E_j=(n+q_j)\,\E[w_j\,\theta\cdot A_jDw_j]\le(n+q_j)\,E_j^{1/2}\big(\E[w_j^2\,\theta\cdot A_j\theta]\big)^{1/2}
\]
by the Cauchy--Schwarz inequality for the nonnegative form $A_j$. By \eqref{eq:weight} and H\"older's inequality with exponents $n$ and $n/(n-1)=\sigma'/2$,
\[
 E_j\le(n+3)^2\,\E[w_j^2\,\theta\cdot A_j\theta]\le C\,\E[\varpi_jw_j^2]\le C\|\varpi_j\|_n\|w_j\|_{\sigma'}^2\le C .
\]
By \eqref{eq:coercive}, $\|Dw_j\|_\sigma^2\le CE_j\le C$, and $\|w_j\|_{\sigma'}=1$. No relation between $\delta_j$ and $\varepsilon_j$ is needed.
\end{proof}

\subsection{Conclusion of the proof}
By Lemma~\ref{lem:wbound}(c) and the compactness of $W^{1,\sigma}(\Sph)\hookrightarrow L^{\sigma'}(\Sph)$, after passing to a subsequence $w_j\rightharpoonup w_\infty$ weakly in $W^{1,\sigma}$ and $w_j\to w_\infty$ in $L^{\sigma'}$. Thus $\|w_\infty\|_{\sigma'}=1$ and $Dw_j\rightharpoonup2w_\infty\theta+\gS w_\infty$ weakly in $L^\sigma(\Sph)$.

\begin{lemma}\label{lem:Aj}
Let $e\coloneqq (\theta'/r,0)$ for $r>0$. Then
\begin{equation}\label{eq:Aj}
 A_j\to I\qquad\text{and}\qquad\frac{A_j-I}{\varepsilon_j}\to L=\log(r/k)\,I+e\otimes e\qquad\text{in }L^{\sigma'}(\Sph).
\end{equation}
\end{lemma}

\begin{proof}
For almost every $\theta$ we have $r>0$, and by \eqref{eq:Dvlimit} both endpoints $Dv_j^0(\theta)$ and $Dv_j(\theta)$ converge to $(\theta'/k,0)\neq0$. The entire segment has the same limit, uniformly in $t\in[0,1]$. The function $\Psi(\varepsilon,\xi)\coloneqq \varepsilon^{-1}(D^2H_{2+\varepsilon}(\xi)-I)$, extended by $\Psi(0,\xi)=\log|\xi|\,I+\hat\xi\otimes\hat\xi$, is continuous on $(-\frac12,\frac12)\times(\R^n\setminus\{0\})$. It follows that $(A_j-I)/\varepsilon_j\to L$ almost everywhere.

By \eqref{eq:weight} these quotients are bounded by $C\varpi_j$, and are therefore bounded in $L^{3n}$. Since $3n>\sigma'$, their $\sigma'$-th powers are uniformly integrable, and Vitali's theorem gives convergence in $L^{\sigma'}$. Multiplying by $\varepsilon_j$ gives $A_j\to I$ in the same space.
\end{proof}

By Lemmas~\ref{lem:testing}(a) and~\ref{lem:wbound}(a), $\PY(A_jDw_j)=0$ for $Y\in C^\infty(\Sph)$. Since $\|(A_j-I)Dw_j\|_1\le\|A_j-I\|_{\sigma'}\|Dw_j\|_\sigma\to0$, we obtain $\PY(2w_\infty\theta+\gS w_\infty)=0$, that is, $(\lS+2n)w_\infty=0$. Hence $w_\infty=Q_C$ on $\Sph$ for a symmetric matrix $C$ with $\tr C=0$.

By Lemma~\ref{lem:wbound}(b) and \eqref{eq:secondmoments}, $C/(n(n+2))=\lim\E[w_j\theta\theta^T]$ is diagonal. This argument also applies when $B$ has multiple eigenvalues.

Now let $Y\in\HH_2$. Splitting $A_j=I+(A_j-I)$ and using Lemma~\ref{lem:testing}(c) with $a=q_j$, we obtain, as in the proof of Lemma~\ref{lem:firstproj},
\[
 \frac{n}{p_j-1}\,\E[Yw_j]=\PY\Big(\frac{A_j-I}{\varepsilon_j}\,Dw_j\Big).
\]
Since $A_j$ is symmetric, we may let $(A_j-I)/\varepsilon_j$ act on the test field. By \eqref{eq:Aj}, $((A_j-I)/\varepsilon_j)(nY\theta-\gS Y)\to L(nY\theta-\gS Y)$ in $L^{\sigma'}$, while $Dw_j\rightharpoonup C\theta$ weakly in $L^\sigma$ (note that $2Q_C\theta+\gS Q_C=C\theta$). Hence
\begin{equation}\label{eq:secondproj}
 n\,\E[YQ_C]=\PY(LC\theta)\qquad(Y\in\HH_2).
\end{equation}

\begin{proof}[Proof of assertion \textup{(i)} of Theorem~\ref{thm:classification}]
We shall show that $C=0$, which contradicts $\|Q_C\|_{\sigma'}=1$. Let $\Pi\coloneqq\diag(I_k,0)$ and $T\coloneqq e^TCe$. Since $C$ is diagonal,
\[
 LC\theta=\log(r/k)\,C\theta+T\Pi\theta,\qquad R_{\Pi C}=r^2T.
\]
Taking $Y=Y_U$ in \eqref{eq:secondproj} and applying \eqref{eq:logtest} with $A=\Pi/k$, we obtain
\begin{equation}\label{eq:finalid}
 \frac{\tr(UC)}{n}-\E[R_C\,e^TUe]=\mathcal P_{Y_U}(T\Pi\theta).
\end{equation}
Since $\gS Y_U=2(U\theta-R_U\theta)$, we have, by \eqref{eq:moment},
\begin{align*}
 \mathcal P_{Y_U}(T\Pi\theta)
 &=n\,\E[Y_U R_{\Pi C}]+2\E[R_U R_{\Pi C}]-2\E[T R_{U\Pi}]\\
 &=\frac{2}{n}\tr(U\Pi C)-2\E[T R_{U\Pi}].
\end{align*}
First take $U=(I-\Pi)C$. Then $U\Pi=0$ and $Ue=0$, so \eqref{eq:finalid} gives $\sum_{i>k}C_{ii}^2=0$. Thus $C=\Pi C$ and $R_C=r^2T$.

Next take $U=C$. Since $e\cdot C\theta=rT$ and $\tr(C^2)/n=\E|C\theta|^2$, \eqref{eq:finalid} becomes
\[
 \E\big|C\theta-(e\cdot C\theta)e\big|^2
 =2\E\big|C\theta-(e\cdot C\theta)e\big|^2.
\]
Thus $C\theta$ is parallel to $e=\Pi\theta/r$ almost everywhere. As in Proposition~\ref{prop:cylinder}, $C$ is a multiple of $\Pi$. Since $\tr C=0$, we conclude that $C=0$, a contradiction.
\end{proof}

Theorem~\ref{thm:positive} follows at once from Theorem~\ref{thm:classification}\textup{(i)}.

\begin{remark}\label{rem:rotations}
The following example explains our choice of coordinates. Let $k<n$, $i\le k<l$, and let $v^0=V_{p,k}$. The infinitesimal rotation of $v^0$ in the $(x_i,x_l)$-plane is a multiple of $\psi=k^{1-q}|x'|^{q-2}x_ix_l$, and differentiating the rotated flux gives
\[
 D^2H_p(Dv^0)\,D\psi=\frac{x_l\,e_i+x_i\,e_l}{k}\quad\text{on }\{x'\neq0\},
\]
a field with zero divergence which extends smoothly across the axis. Moreover, $D\psi$ is locally integrable because $q-2>-1$. Thus $\psi$ solves the linearized equation at $v^0$ in the sense of distributions, and $\psi\to x_ix_l/k$ as $p\to2$. Such limits are traceless forms $Q_C$ with $C$ supported in the mixed block, and they are excluded by the diagonality of $C$ obtained from Lemma~\ref{lem:wbound}(b).
\end{remark}

\section{Classification of homogeneous solutions in the plane}\label{sec:plane}

To prove Theorem~\ref{thm:plane} we shall use $y=Dv(x)$ as the new independent variable. Two difficulties arise. The gradient may vanish away from the origin and, even when it does not, it may take the same value at several points. The function $P=qv-|Dv|^p$ will enable us to distinguish these cases.

Throughout this section $n=2$. Until Proposition~\ref{rem:pharmonic}, we assume that $1<p<\infty$, $p\ne2$, and that $v\in W^{1,p}_{\loc}(\R^2)$ is a $q$-homogeneous weak solution of $\Delta_pv=1$ in $\R^2$. We write $\theta=(\cos t,\sin t)$, $\tau=(-\sin t,\cos t)$, $v(r\theta)=r^qg(t)$ and
\[
 \F_p(Dv)(r\theta)=r\,\big(a(t)\,\theta+c(t)\,\tau\big).
\]

\subsection{The angular equation}
\begin{lemma}\label{lem:angular}
We have $g\in C^1(S^1)$, $(a,c)=\F_p(qg,g')$, $a\in C^0(S^1)$, $c\in C^1(S^1)$ and
\begin{equation}\label{eq:angular}
 c'=1-2a .
\end{equation}
Moreover, $v$ is of class $C^1$ on $\R^2\setminus\{0\}$. In the open cone where $Dv\neq0$, $v$ is of class $C^\infty$ and satisfies $\tr(D^2H_p(Dv)D^2v)=1$ in the classical sense. There are only finitely many critical directions, i.e., directions in which $Dv=0$.
\end{lemma}

\begin{proof}
By Lemma~\ref{lem:homog}, $g\in W^{1,p}(S^1)$ and $Dv(r\theta)=r^{q-1}(qg\,\theta+g'\tau)$. Since $\F_p$ commutes with rotations and $(q-1)(p-1)=1$, we obtain $(a,c)=\F_p(qg,g')$ with $a,c\in L^q(S^1)$. Applying Lemma~\ref{lem:testing}(a) in the plane, we have
\[
 \int_0^{2\pi}(2aY-cY')\,dt=\int_0^{2\pi}Y\,dt
 \qquad\text{for all }Y\in C^\infty(S^1).
\]
Thus \eqref{eq:angular} holds in the weak sense. It follows that $c\in W^{1,q}(S^1)$, so that both $g$ and $c$ are continuous.

To see that $g'$ is continuous, write $c=h(qg,g')$, where $h(s,z)$ is the second component of $\F_p(s,z)$. For fixed $s$, $h(s,\cdot)$ is strictly increasing by the strict monotonicity of $\F_p$ and tends to $\pm\infty$ as $z\to\pm\infty$. The solution $z$ of $h(s,z)=c$ depends continuously on $(s,c)$, since the inequalities $h(s,z-\varepsilon)<c<h(s,z+\varepsilon)$ persist under small changes of $(s,c)$. Thus $g\in C^1$, $a$ is continuous and \eqref{eq:angular} gives $c\in C^1$.

Since $h_z(s,z)>0$ for $(s,z)\ne(0,0)$, the implicit function theorem gives $g'$ as a smooth function of $(g,c)$ wherever $Dv\ne0$. The same holds for $c'$ by \eqref{eq:angular}, and the assertions concerning $v$ follow. At a critical direction $a=c=0$ and $c'=1$, so each such direction is isolated. The set of critical directions is closed in $S^1$ and is therefore finite.
\end{proof}

\subsection{A \texorpdfstring{$P$}{P}-function}
Let $\mathcal C\coloneqq \{x\neq0:\ Dv(x)\neq0\}$. We introduce the auxiliary function $P$ and the matrix $K$ by
\[
 P\coloneqq q\,v-|Dv|^p\quad(x\ne0),\qquad K\coloneqq D^2H_p(Dv)>0\quad(x\in\mathcal C).
\]
The function $P$ is continuous on $\R^2\setminus\{0\}$ and vanishes in every critical direction, since $qv=x\cdot Dv$. When $u$ is the $p$-torsion function and $v=M-u$, we have $M-P/q=u+\frac{p-1}{p}|Du|^p$. For maximum principles in the problem of torsional creep and for $P$-functions we refer to \cite{PP,Sperb}. In our case we shall relate the sign of $P$ to that of $\det D^2v$.

\begin{lemma}\label{lem:Pfunction}
On $\mathcal C$,
\begin{equation}\label{eq:Pfunction}
 DP=p\,\det(D^2v)\,\adj(K)\,x,\qquad q\,P=p\,\det(D^2v)\,x^T\adj(K)\,x .
\end{equation}
In particular, $\sgn P=\sgn\det D^2v$. On $S^1\cap\mathcal C$ we have
\[
 \frac{d}{dt}P(\theta(t))=\beta(t)\,P(\theta(t)),\qquad
 \beta\coloneqq q\,\frac{\tau^T\adj(K)\,\theta}{\theta^T\adj(K)\,\theta},\qquad
 |\beta|\le\frac q2\Big(\max\big\{p-1,\tfrac1{p-1}\big\}-1\Big).
\]
\end{lemma}

\begin{proof}
By homogeneity, $D^2v\,x=(q-1)Dv$ and $K\,Dv=(p-1)\F_p(Dv)$, so that $KD^2v\,x=\F_p(Dv)$. Differentiating $P$ and using $p(q-1)=q$, we obtain
\[
 DP=q\,Dv-p\,D^2v\,\F_p(Dv)=p\,D^2v\,(I-KD^2v)\,x.
\]
Since $\adj M=(\tr M)I-M$ for every $2\times2$ matrix $M$ and $\tr(KD^2v)=1$, we have $I-KD^2v=\adj(KD^2v)=\adj(D^2v)\adj(K)$. The first identity in \eqref{eq:Pfunction} follows from $D^2v\adj(D^2v)=\det(D^2v)I$. The second follows from $x\cdot DP=qP$.

Taking the scalar product of $DP$ with $\tau$ and using the second identity gives the equation for $P$ on the circle. If $\lambda_-\le\lambda_+$ are the eigenvalues of $\adj K$, then $|\tau^T\adj(K)\theta|\le(\lambda_+-\lambda_-)/2$ and $\theta^T\adj(K)\theta\ge\lambda_-$. Since the two eigenvalues are $|Dv|^{p-2}$ and $(p-1)|Dv|^{p-2}$, we obtain the stated bound for $\beta$, independently of $|Dv|$.
\end{proof}

In the polar frame $(\theta,\tau)$ the Hessian of a function $r^af(t)$ is
\begin{equation}\label{eq:polarHess}
 r^{a-2}\begin{pmatrix}a(a-1)f & (a-1)f'\\ (a-1)f' & f''+af\end{pmatrix}.
\end{equation}

\begin{lemma}\label{lem:dichotomy}
Exactly one of the following holds.
\begin{enumerate}
\item[\textup{(a)}] $P\equiv0$ on $\R^2\setminus\{0\}$ and $v=V_{p,1}\circ R$ for a rotation $R$.
\item[\textup{(b)}] $Dv\neq0$ and $P>0$ on $\R^2\setminus\{0\}$. In this case $v>0$ and $D^2v>0$ there.
\item[\textup{(c)}] $Dv\neq0$ and $P<0$ on $\R^2\setminus\{0\}$. In this case $v$ changes sign.
\end{enumerate}
\end{lemma}

\begin{proof}
On each component $I$ of the set of noncritical directions, Lemma~\ref{lem:Pfunction} gives
\[
 P(\theta(t))=P(\theta(t_1))\exp\left(\int_{t_1}^t\beta(s)\,ds\right),\qquad t,t_1\in I.
\]
If there is a critical direction, every such arc has a critical endpoint. As $t$ approaches this endpoint, $P(\theta(t))$ tends to zero, whereas the exponential has a positive limit since $\beta$ is bounded. Thus $P\equiv0$ on $I$. If there are no critical directions, the same formula shows that $P$ either vanishes identically or has a strict sign.

Suppose first that $P\equiv0$ on $\mathcal C$. By \eqref{eq:Pfunction}, $\det D^2v=0$ there. Since $D^2v\,x=(q-1)Dv\neq0$, the range of $D^2v$ is precisely $\R Dv$. In particular, $\frac{d}{dt}Dv(\theta(t))=D^2v\,\tau$ is parallel to $Dv$. On each component $I$ the direction of $Dv$ is therefore a fixed unit vector $e$. From $x\cdot Dv=qv=|Dv|^p$ we obtain
\[
 x\cdot e=|Dv|^{p-1}>0,\qquad v(x)=\frac{(x\cdot e)^q}{q}
\]
on the sector spanned by $I$. In particular, $I\ne S^1$.

At either endpoint of $I$ we have $Dv=0$ and therefore $x\cdot e=0$. It follows that $I$ is the half-circle $\{x\in S^1:x\cdot e>0\}$. Since there are only finitely many critical directions, there must be two complementary half-circles. Thus $v(x)=|x\cdot e|^q/q$.

If $P>0$, then $qv=P+|Dv|^p>0$. Since $\det D^2v>0$ and $x^TD^2v\,x=q(q-1)v>0$, the Hessian is positive definite.

Finally, let $P<0$. Integrating \eqref{eq:angular} gives $\int_0^{2\pi}a(t)\,dt=\pi$, so $a$ and hence $g$ are positive somewhere. At a minimum of $g$ we have $g'=0$ and $g\ne0$, since $Dv\ne0$. If $g$ were positive there, both diagonal entries in \eqref{eq:polarHess} would be positive and the off-diagonal entries would vanish, contrary to $\det D^2v<0$. Thus $g$ changes sign.
\end{proof}

\subsection{The gradient map}
Assume that \textup{(b)} or \textup{(c)} of Lemma~\ref{lem:dichotomy} holds. Since $Dv$ is homogeneous of degree $q-1>0$, it maps the ray through $\theta$ bijectively onto the ray through $Dv(\theta)$. It remains to examine how the direction of $Dv(\theta(t))$ varies with $t$. Let $\phi(t)$ be a continuous determination of its argument on $\R$.

\begin{lemma}\label{lem:phase}
We have $\phi'=\det(D^2v)/((q-1)|Dv|^2)$ on $S^1$. In case \textup{(b)}, $\phi(t+2\pi)=\phi(t)+2\pi$. In case \textup{(c)}, $\phi(t+2\pi)=\phi(t)-2\pi \ell$ for an integer $\ell\ge1$.
\end{lemma}

\begin{proof}
Writing $\xi\times\zeta\coloneqq\xi_1\zeta_2-\xi_2\zeta_1$ and using $D^2v\,\theta=(q-1)Dv$ on $S^1$, we obtain
\[
 |Dv|^2\phi'=Dv\times(D^2v\,\tau)=\frac{(D^2v\,\theta)\times(D^2v\,\tau)}{q-1}
 =\frac{\det D^2v}{q-1}.
\]
In case (b), $\theta\cdot Dv=qv>0$, so that $\phi(t)-t$ stays in an interval of length $\pi$. Its increment over a period is a multiple of $2\pi$ and must therefore vanish. In case (c), $\phi$ is strictly decreasing and its increment over a period is a negative multiple of $2\pi$.
\end{proof}

If $P>0$, the direction of $Dv$ makes one complete turn as $t$ increases from $0$ to $2\pi$. If $P<0$, it makes $\ell$ turns in the opposite direction. In the latter case we can still recover $x$ from $y=Dv(x)$ if we specify the argument of $y$ modulo $2\pi\ell$.

Putting $\ell=1$ when $P>0$, we may treat both cases together. Let
\[
 \mathcal Y_\ell\coloneqq(0,\infty)\times(\R/2\pi\ell\Z),\qquad
 (\varrho,\varphi)\longmapsto\varrho(\cos\varphi,\sin\varphi).
\]
We use the local Euclidean coordinates given by this map. In scalar products and in $H_p(y)$ we identify $y\in\mathcal Y_\ell$ with its image in the punctured plane. By Lemma~\ref{lem:phase}, $\varphi=\phi(t)$ determines $t$ uniquely modulo $2\pi$. The relation $\varrho=r^{q-1}|Dv(\theta(t))|$ then determines $r$. Thus the map
\[
 r\theta(t)\longmapsto\big(r^{q-1}|Dv(\theta(t))|,\phi(t)\bmod 2\pi\ell\big)
\]
is a diffeomorphism of $\R^2\setminus\{0\}$ onto $\mathcal Y_\ell$.

\subsection{Reduction to an ordinary differential equation}\label{subsec:dual}
Let $x=x(y)$ denote the inverse map. As in the Legendre transformation, we put
\[
 Z(y)\coloneqq x(y)\cdot y-v(x(y)).
\]
Since $y=Dv(x)$, differentiation gives $DZ=x$ and $D^2Z=(D^2v)^{-1}$. By Euler's identity, $pZ=x\cdot y=qv$. Thus $Z$ is homogeneous of degree $p$ and
\[
 p(Z-H_p)=P(x).
\]
To find the equation satisfied by $Z-H_p$, put $A\coloneqq D^2H_p(y)$ and $L\coloneqq D^2Z(y)$. For $2\times2$ matrices, with $L$ invertible, we have
\begin{equation}\label{eq:det2}
 \det(L-A)=\det L\,\big(1-\tr(L^{-1}A)\big)+\det A.
\end{equation}
Consequently the equation $\tr(D^2H_p(Dv)D^2v)=1$ is equivalent to
\[
 \det D^2(Z-H_p)=\det D^2H_p.
\]
We now write
\begin{equation}\label{eq:dual}
 Z=H_p\pm W,\qquad W(y)\coloneqq\frac{|y|^p}{p}\,b(\varphi)^p,
\end{equation}
where the sign is that of $P$ and $b$ is positive, smooth and $2\pi\ell$-periodic. In either case \eqref{eq:polarHess} gives
\[
 (p-1)|y|^{2p-4}b^{2p-1}(b''+b)=\det D^2W=\det A=(p-1)|y|^{2p-4}.
\]
Thus $b$ satisfies
\begin{equation}\label{eq:oscillator}
 b''+b=b^{1-2p}.
\end{equation}
Notice that $D^2W$ is positive definite, since its determinant and its radial entry are positive.

When $\ell=1$, the function $\widetilde W\coloneqq W/\sqrt{p-1}$ satisfies $\det D^2\widetilde W=|y|^{2p-4}$ in the punctured plane. Homogeneous solutions of this equation were studied by P.~Daskalopoulos and O.~Savin \cite[Proposition~5.1]{DS}. For the relation with curvature flows, see also B.~Choi, K.~Choi and S.~Kim \cite[Section~2]{CCK}. When $\ell>1$, $W$ need only be defined on $\mathcal Y_\ell$. For the corresponding immersed curves see \cite[Theorem~1.7]{Andrews} and, for a more general equation, \cite[Theorem~1.6]{LW}.

Conversely, let $b$ be a positive $2\pi\ell$-periodic solution of \eqref{eq:oscillator} and define $Z$ by \eqref{eq:dual}. Suppose that $DZ$ maps $\mathcal Y_\ell$ diffeomorphically onto $\R^2\setminus\{0\}$. For $x\ne0$ put
\[
 v(x)\coloneqq x\cdot y-Z(y)=(p-1)Z(y),\qquad y=(DZ)^{-1}(x).
\]
The point $y$ on $\mathcal Y_\ell$ is uniquely determined by $x$. Replacing $x$ by $tx$, $t>0$, replaces $y$ by $t^{q-1}y$, since $DZ$ is homogeneous of degree $p-1$. Thus $v(tx)=t^qv(x)$. Differentiation gives $Dv(x)=y$ in local Euclidean coordinates and $D^2v(x)=L^{-1}$. Since $\det(L-A)=\det A$, \eqref{eq:det2} gives $\Delta_pv=1$ off the origin. By Lemmas~\ref{lem:homog} and~\ref{lem:testing}(a), $v\in W^{1,p}_{\loc}(\R^2)$ and the equation holds in the whole plane.

\subsection{The period function}
Multiplying \eqref{eq:oscillator} by $2b'$ and integrating, we obtain $(b')^2+\mathcal V(b)=E$, where $\mathcal V(b)\coloneqq b^2+b^{2-2p}/(p-1)$. The function $\mathcal V$ is strictly convex on $(0,\infty)$, tends to $\infty$ at both ends and has its minimum at $b=1$. Thus every nonconstant positive solution is periodic and oscillates between two simple turning points $b_-<1<b_+$ with $\mathcal V(b_-)=\mathcal V(b_+)=E$. We denote by $T(R)$ its least period, where $R\coloneqq b_+/b_->1$. Inserting $b_+=Rb_-$ in $\mathcal V(b_-)=\mathcal V(b_+)$, we get
\[
 b_-^{2p}=\frac{1-R^{2-2p}}{(p-1)(R^2-1)},
\]
so that $R$ determines $E$ and the solution up to a translation of the independent variable. Moreover, $T(R)=2\int_{b_-}^{b_+}(E-\mathcal V(b))^{-1/2}\,db$ depends continuously on $R$, since $b_\pm$ are simple zeros of $E-\mathcal V$ and depend continuously on $R$.

For $\ell=1$, the energy identity and \eqref{eq:oscillator} give, off the origin,
\[
 \Delta W=(p-1)E(pW)^{(p-2)/p}.
\]
Thus $W$ is a stream function for the stationary Euler equations in the plane. For $p>2$, X.~Luo and R.~Shvydkoy \cite{LuoS} obtained the same threshold $9/2$ and the same count of nonradial elliptic profiles as in Theorem~\ref{thm:plane}\textup{(b)}.

\begin{proposition}[{\cite{Andrews}}]\label{prop:period}
Let $p>1$, $p\neq2$. The function $T$ is strictly monotone on $(1,\infty)$, decreasing if $1<p<2$ and increasing if $p>2$, and
\[
 \lim_{R\to1}T(R)=\frac{2\pi}{\sqrt{2p}},\qquad \lim_{R\to\infty}T(R)=\pi .
\]
Hence $T$ maps $(1,\infty)$ bijectively onto the open interval with endpoints $2\pi/\sqrt{2p}$ and $\pi$.
\end{proposition}

B.~Andrews obtained \eqref{eq:oscillator} in his study of curves shrinking under a power of their curvature. More precisely, his equation \cite[(2.3)]{Andrews} is $u''+u=u^{-1/\alpha}$ with $\alpha=1/(2p-1)$ in our case. The angle $\Theta(\alpha,R)$ between consecutive extrema \cite[Definition~2.1]{Andrews} is half the period. Thus
\[
 T(R)=2\Theta(\alpha,R),\qquad
 \sqrt{\frac{\alpha}{1+\alpha}}=\frac1{\sqrt{2p}}.
\]
The limits are given in \cite[Theorem~3.1]{Andrews} and in \cite[Theorem~3.1]{LW}, where the parameters of Li and Wan are $(2-2p,2)$. By \cite[Corollary~5.6]{Andrews}, $\Theta$ increases strictly with $R$ for $0<\alpha<1/3$ and decreases strictly for $1/3<\alpha\le1$. These alternatives correspond here to $p>2$ and $1<p<2$, respectively. For $p=2$ the energy identity gives $(b^2)^{\prime\prime}+4b^2=2E$, so that every nonconstant positive solution has least period $\pi$. For an extension to the planar isotropic $L_p$ dual Minkowski problem, see H.~Li and Y.~Wan \cite{LW}.

\subsection{Positive solutions}\label{subsec:positive}
In case (b) of Lemma~\ref{lem:dichotomy} we have $\ell=1$ and $b$ is $2\pi$-periodic. Since $D^2v>0$ off the origin and $v$ is $C^1$ at the origin by homogeneity, $v$ is convex. Thus $Z=H_p+W$ is its Legendre transform.

If $b\equiv1$, then $Z=2|y|^p/p$ and $v=Z^*=|x|^q/(q2^{q-1})=V_{p,2}$. Otherwise the least period of $b$ is $2\pi/N$ for an integer $N\ge1$. By Proposition~\ref{prop:period} this period lies strictly between $\pi$ and $2\pi/\sqrt{2p}$. For $1<p<2$ this would give $1<\sqrt{2p}<N<2$, which is impossible. For $p>2$ we obtain $3\le N<\sqrt{2p}$, so that $p>9/2$. For each such $N$ the period determines $R$, and consequently $b$ up to translation and $v$ up to rotation.

Conversely, let $3\le N<\sqrt{2p}$ be an integer. By Proposition~\ref{prop:period} we may choose $b$ with least period $2\pi/N$. Put $Z=H_p+W$ as in \eqref{eq:dual}. Then $D^2Z>0$ off the origin and $Z$ extends to a $C^1$ function on $\R^2$ with $DZ(0)=0$. Thus $Z$ is strictly convex, also on lines through the origin. For each $x\ne0$ the function $Z(y)-x\cdot y$ tends to infinity as $|y|\to\infty$ and has a unique minimum at a point $y\ne0$. Hence $DZ(y)=x$ has exactly one solution and, by the inverse function theorem, $DZ$ is a diffeomorphism of the punctured plane onto itself. The construction in Subsection~\ref{subsec:dual} gives $v=Z^*$ with $v>0$ and $D^2v>0$ off the origin.

A rotation leaves $v$ invariant if and only if it leaves $Z$ invariant, i.e., if and only if its angle is an integral multiple of $2\pi/N$. Thus the group of rotational symmetries of $v$ is cyclic of order $N$. The domain $K\coloneqq \{v<1/q\}$ is bounded and convex, and homogeneity gives $\rho_K=(qv)^{1/q}$. By Proposition~\ref{prop:reduction}(b), the $p$-torsion function $u$ of $K$ satisfies $(M-u)^{1/q}=q^{-1/q}\rho_K$. If $K$ were a disc, its centre would be the unique maximum point of its torsion function, namely $0$, and $v$ would be radial.

\subsection{Sign-changing solutions}\label{subsec:signed}

For $P<0$ we have $Z=H_p-W$. To determine the least period of $b$, we count the turns made by $x=DZ(y)$ as $\varphi$ increases from $0$ to $2\pi\ell$.

\begin{lemma}\label{lem:winding}
In case \textup{(c)} of Lemma~\ref{lem:dichotomy}, $b$ is not constant, and the number $\nu$ of least periods of $b$ contained in $[0,2\pi \ell)$ satisfies $\nu=\ell+1$. Consequently the least period of $b$ is $2\pi \ell/(\ell+1)$.
\end{lemma}

\begin{proof}
If $b\equiv1$, then $Z=H_p-W=0$, which is impossible since $DZ=x\neq0$. On $|y|=1$, the components of $x=DZ(y)$ in the rotating frame $(\hat y,\hat y^\perp)$ are
\[
 \big(1-b^p,-b^{p-1}b'\big).
\]
They cannot both vanish, since the initial conditions $b=1$ and $b'=0$ in \eqref{eq:oscillator} would give $b\equiv1$. At a minimum of $b$ this vector points along the positive first axis. As $b$ increases to its maximum the vector passes through the lower half-plane to the negative first axis. It returns through the upper half-plane as $b$ decreases. Its argument relative to the frame thus changes by $-2\pi$ in each least period.

As $\varphi$ increases by $2\pi \ell$, the frame turns through $2\pi \ell$. On the other hand, the argument of $x$ in fixed coordinates is the inverse $t(\varphi)$ of $\phi(t)$. Since $\phi(t+2\pi)=\phi(t)-2\pi \ell$, we have $t(\varphi+2\pi \ell)=t(\varphi)-2\pi$. Adding the changes of angle, we obtain
\[
 2\pi \ell-2\pi\nu=-2\pi,
\]
as asserted.
\end{proof}

Since $2\pi\ell/(\ell+1)\ge\pi$, Proposition~\ref{prop:period} and Lemma~\ref{lem:winding} give
\[
 \pi<\frac{2\pi\ell}{\ell+1}<\frac{2\pi}{\sqrt{2p}},\qquad\text{or equivalently}\qquad
 \sqrt2<\sqrt{2p}<1+\frac1\ell<2.
\]
It follows that $1<\ell<1/(\sqrt2-1)=1+\sqrt2$. Thus $\ell=2$, $\nu=3$ and $1<p<9/8$. The least period is $4\pi/3$ and determines $b$ up to translation. After a rotation and a change of scale, the curve $\Gamma_{2,3,\alpha}$ of \cite[Theorem~1.7]{Andrews} has support function $b$, where $\alpha=1/(2p-1)$. Indeed, the normal turns through $4\pi$ and the curvature $(b''+b)^{-1}=b^{2p-1}$ has three maxima.

Conversely, let $1<p<9/8$. By Proposition~\ref{prop:period} there is a positive solution $b$ of \eqref{eq:oscillator} with least period $4\pi/3$. We regard $b$ as a function on $\R/4\pi\Z$ and put $Z=H_p-W$ on $\mathcal Y_2$. It remains to show that $DZ$ is a diffeomorphism of $\mathcal Y_2$ onto the punctured plane.

As in the proof of Lemma~\ref{lem:winding}, the components $1-b^p$ and $-b^{p-1}b'$ of $DZ$ on $|y|=1$ cannot vanish simultaneously, since $b$ is nonconstant. By homogeneity, $D^2Z(y)y=(p-1)DZ(y)\ne0$.

Now $D^2H_p$ and $D^2W$ are positive definite and have the same determinant. Their difference $D^2Z$ is nonzero and must be indefinite, since adding a nonzero positive semidefinite matrix to a positive definite matrix strictly increases its determinant. Thus $\det D^2Z<0$. As in Lemma~\ref{lem:phase},
\[
 \frac{d}{d\varphi}\arg DZ(\hat y(\varphi))=\frac{\det D^2Z}{(p-1)|DZ|^2}<0.
\]
As $\varphi$ increases from $0$ to $4\pi$, the frame makes two turns and $b$ completes three periods. By the calculation in Lemma~\ref{lem:winding}, the argument of $DZ$ therefore decreases by exactly $2\pi$. Thus each direction occurs exactly once. Since $DZ(\varrho\hat y)=\varrho^{p-1}DZ(\hat y)$, this proves our assertion.

The solution constructed from $Z$ satisfies
\[
 v(x)=(p-1)Z(y)=\frac{p-1}{p}|y|^p(1-b^p),\qquad x=DZ(y).
\]
In each of its three periods on $\R/4\pi\Z$, $b$ crosses the value $1$ twice. Since $DZ$ maps rays bijectively onto rays, $v$ has exactly six nodal rays and changes sign across each of them.

Finally, the least period determines $b$ up to translation. Replacing $b(\varphi)$ by $b(\varphi+\alpha)$ replaces $Z$ by $Z\circ R_\alpha$, where $R_\alpha$ adds $\alpha$ to the angular coordinate on $\mathcal Y_2$. The corresponding solution is $v\circ R_\alpha$, with $R_\alpha$ now denoting the usual rotation of the plane. In particular, adding $2\pi$ exchanges the two sheets and leaves $v$ unchanged. This proves uniqueness up to rotation.

\begin{proof}[Proof of Theorem~\ref{thm:plane}]
The result follows from Lemma~\ref{lem:dichotomy} and Subsections~\ref{subsec:positive} and~\ref{subsec:signed}. We denote the nonradial positive solutions by $v_{p,N}$ and the sign-changing solution by $v_p^\sharp$. The solutions are distinguished by their signs, their zero sets or their groups of rotational symmetries.
\end{proof}

\begin{proof}[Proof of Corollary~\ref{cor:radii}]
(i) By Proposition~\ref{prop:reduction}, a bounded convex domain in which $(M-u)^{1/q}$ is convex corresponds to a solution which is positive off the origin, hence, by Theorem~\ref{thm:plane}, to $V_{p,2}$ or, if $p>9/2$, to some $v_{p,N}$. The domains $\{v_{p,N}<1/q\}$ satisfy this convexity condition and are not discs. The same list describes the nonnegative solutions, with $V_{p,1}$ added.

(ii) follows directly from Theorem~\ref{thm:plane}. Finally, if $v(x_1,x_2)$ is a $q$-homogeneous solution in $\R^2$, then $\tilde v(x)\coloneqq v(x_1,x_2)$ is a $q$-homogeneous solution in $\R^n$ by Fubini's theorem. For $1<p<9/8$, the solution $v_p^\sharp$ therefore gives a sign-changing solution in every dimension $n\ge2$.
\end{proof}

The following result is a consequence of the classical theory of planar $p$-harmonic functions. For $p\ne2$, see G.~Aronsson \cite{Aronsson} and V.~G.~Tkachev \cite[Lemma~2.2 and Proposition~2.4]{Tkachev}. We give a direct proof.

\begin{proposition}\label{rem:pharmonic}
For $1<p<\infty$, a nonzero $q$-homogeneous weak solution of $\Delta_pv=0$ in $\R^2$ exists if and only if $p=2$ or $p=9/8$.
\end{proposition}

\begin{proof}
As before, write $v(r\theta)=r^qg(t)$ and $(a,c)=\F_p(qg,g')$. Now $c'=-2a$. The regularity argument in Lemma~\ref{lem:angular} gives $g\in C^1(S^1)$ and smoothness wherever $\varrho>0$, with $\varrho\coloneqq |(qg,g')|$. For $v\not\equiv0$, choose a component of $\{\varrho>0\}$ on the real line. On this interval we can choose a smooth angle $\psi$ such that
\[
 (qg,g')=\varrho(\cos\psi,\sin\psi),\qquad
 (a,c)=\varrho^{p-1}(\cos\psi,\sin\psi).
\]
Differentiating $qg$ and $c$ gives
\[
 \begin{pmatrix}\cos\psi&-\sin\psi\\(p-1)\sin\psi&\cos\psi\end{pmatrix}
 \binom{\varrho'/\varrho}{\psi'}=\binom{q\sin\psi}{-2\cos\psi}.
\]
Put $\Lambda\coloneqq 2\cos^2\psi+p\sin^2\psi$. The determinant of this system is $\Lambda-1\ge\min\{1,p-1\}>0$. Solving for $\psi'$ and $\varrho'/\varrho$, we obtain
\begin{equation}\label{eq:phase}
 \psi'=-\frac{\Lambda}{\Lambda-1},\qquad
 \frac{\varrho'}{\varrho}=\frac{(q-2)\sin\psi\cos\psi}{\Lambda-1}.
\end{equation}
Since $\Lambda'=2(p-2)\psi'\sin\psi\cos\psi$ and $(p-1)(q-2)=2-p$, integration gives
\[
 \varrho^{2(p-1)}=C\Lambda,\qquad C>0.
\]
As $\Lambda\ge\min\{2,p\}$, continuity of $\varrho$ rules out any finite endpoint of the interval. Thus $\varrho$ is positive on the whole line.

By \eqref{eq:phase}, $\psi'<-1$. After one full turn $\varrho$ returns to its initial value, and no smaller turn can restore the pair $(qg,g')$. The time for a full turn is independent of the starting angle since the angular velocity is $2\pi$-periodic in $\psi$. Since every period of $g$ is also a period of $g'$, the least period of $g$ is
\[
 T=\int_0^{2\pi}\frac{\Lambda-1}{\Lambda}\,d\psi
 =2\pi-4\int_0^\infty\frac{ds}{2+ps^2}
 =2\pi\left(1-\frac1{\sqrt{2p}}\right),
\]
where we have put $s=\tan\psi$ in the first quadrant. Since $g$ is $2\pi$-periodic and $T<2\pi$, we have $2\pi=NT$ for some integer $N>1$. Consequently
\[
 1-\frac1{\sqrt{2p}}=\frac1N,\qquad
 p=\frac{N^2}{2(N-1)^2}.
\]
It follows from $p>1$ that $1<N<2+\sqrt2$. Thus $N=2$ or $N=3$, giving $p=2$ or $p=9/8$, respectively.

Conversely, for either exponent solve the first equation in \eqref{eq:phase} with $\psi(0)=0$. Its right-hand side is smooth and bounded, so the solution exists on the whole line. Put $\varrho\coloneqq \Lambda^{1/[2(p-1)]}$ and $g\coloneqq \varrho\cos\psi/q$. Logarithmic differentiation gives the second equation in \eqref{eq:phase}. The two rows of the system then give $g'=\varrho\sin\psi$ and $c'=-2a$. We have $g(0)>0$, and $g$ is $2\pi$-periodic since $NT=2\pi$. Thus $v=r^qg$ solves the equation off the origin. By Lemma~\ref{lem:homog}, $v\in W^{1,p}_{\loc}(\R^2)$. Its flux is homogeneous of degree one and is $O(|x|)$ near zero. Lemma~\ref{lem:testing}(a) therefore extends the weak equation across the origin.
\end{proof}
It follows from Proposition~\ref{rem:pharmonic} and Corollary~\ref{cor:radii}\textup{(ii)} that, in the plane, the two conclusions of Theorem~\ref{thm:classification} hold simultaneously if and only if $9/8<p\le9/2$ and $p\ne2$. At $p=9/8$, \textup{(i)} holds but \textup{(ii)} fails. Thus the largest admissible value of $\eta_2$ is $7/8$.

\section{Bifurcation from the ball}\label{sec:bifurcation}

Let $n\ge3$. At $p_3=3(n+1)/n$ the kernel of the linearized operator is the whole space $\HH_3$. To construct the $N_n$ branches of Theorem~\ref{thm:bifurcation}, we shall choose groups of symmetries for which the space of invariant cubic harmonics is one-dimensional.

\subsection{The equation on the sphere}
Fix $\mu\in(0,1)$. For $w\in C^{2,\mu}(\Sph)$ with $1+w>0$ we put
\begin{equation}\label{eq:vw}
 v_w(x)\coloneqq \frac{|x|^q}{q\,n^{q-1}}\,\big(1+w(\theta)\big)^{q-1},\qquad\theta\coloneqq \frac{x}{|x|},
\end{equation}
so that $v_0=V_{p,n}$. The exponent $q-1$ is chosen so that the radial component of $\F_p(Dv_w)$ contains the factor $1+w$. Put
\[
 C_p(w)\coloneqq \Big(1+\frac{|\gS w|^2}{p^2(1+w)^2}\Big)^{(p-2)/2},\qquad G(p,w)\coloneqq \diver_S\big(C_p(w)\gS w\big)+np\big((1+w)C_p(w)-1\big).
\]

\begin{lemma}\label{lem:scalar}
On $\R^n\setminus\{0\}$ we have
\[
 \F_p(Dv_w)=\frac{|x|}{n}\,C_p(w)\Big((1+w)\theta+\frac{\gS w}{p}\Big),\qquad \Delta_pv_w-1=\frac{G(p,w)}{np}.
\]
In particular, $\Delta_pv_w=1$ weakly in $\R^n$ if and only if $G(p,w)=0$. Moreover, $D_wG(p,0)=\lS+np$.

There exists $\epsilon_0>0$ such that, if $G(p,w)=0$, $\|w\|_{C^2}<\epsilon_0$ and $|p-p_3|<\epsilon_0$, then $w\in C^\infty(\Sph)$ and $v_w$ is convex in $\R^n$, with $D^2v_w>0$ off the origin. The set $\Omega_w\coloneqq \{v_w<1/q\}$ is a bounded convex domain with smooth uniformly convex boundary and radial function $(n/(1+w))^{1/p}$. Its $p$-torsion function $u=1/q-v_w$ attains its maximum only at the origin and $(M-u)^{1/q}$ is convex.
\end{lemma}

\begin{proof}
Since $(q-1)/q=1/p$, by \eqref{eq:gradhom} we have
\[
 Dv_w=|x|^{q-1}n^{1-q}(1+w)^{q-1}\Big(\theta+\frac{\gS w}{p(1+w)}\Big).
\]
The formula for $\F_p(Dv_w)$ follows from $(q-1)(p-1)=1$. Taking the divergence and recalling that $\diver(|x|(A\theta+B))=nA+\diver_S B$ for $A,B$ defined on $\Sph$ and $B$ tangential, we obtain the second identity. The equation extends across the origin by Lemma~\ref{lem:testing}(a). Since $C_p(0)=1$ and $D_wC_p(0)=0$, we also have $D_wG(p,0)=\lS+np$.

In local coordinates the equation $G(p,w)=0$ takes the form
\[
 a^{ij}(y,w,\partial w)\,\partial_{ij}w+b(y,w,\partial w)=0,
\]
where $a^{ij}$ and $b$ are smooth functions of their arguments for $1+w>0$. In an orthonormal frame the matrix of the principal part is
\[
 C_p(w)\Big(I+(p-2)\frac{\gS w\otimes\gS w}{p^2(1+w)^2+|\gS w|^2}\Big).
\]
Hence the equation is uniformly elliptic for $p$ close to $p_3$ and $\|w\|_{C^1}$ small. If $w\in C^{k+2,\mu}$, the coefficients $a^{ij}$ and the function $b$, evaluated at $(y,w,\partial w)$, belong to $C^{k+1,\mu}$. By interior Schauder regularity for the resulting linear equation \cite[Theorem~6.17]{GT}, we obtain $w\in C^{k+3,\mu}$. Starting with $k=0$, we conclude that $w\in C^\infty(\Sph)$.

The Hessian of $v_0$ is positive definite on $\Sph$. For $|p-p_3|$ and $\|w\|_{C^2}$ sufficiently small this is also true of $D^2v_w$ on $\Sph$ and, by homogeneity, on $\R^n\setminus\{0\}$. On each line through the origin the derivative of $v_w$ is continuous and vanishes at the origin. Thus $v_w$ is convex on $\R^n$.

Solving $v_w(R\theta)=1/q$ gives the stated radial function. By Euler's identity $Dv_w$ does not vanish on $\partial\Omega_w$. The second fundamental form is the restriction of $D^2v_w/|Dv_w|$ to the tangent space and is positive definite. Finally, the gauge of $\Omega_w$ is $(qv_w)^{1/q}$, and the remaining assertions follow from Proposition~\ref{prop:reduction}(b).
\end{proof}

\subsection{Reduction to the cubic spherical harmonics}\label{subsec:cubics}
We first consider the equation without imposing any symmetry. Let $\Pi_3$ be the $L^2$-orthogonal projection onto $\HH_3$ and write $w=h+z$, where $h=\Pi_3w$. Since $np_3=\lambda_3$, the Fredholm alternative and Schauder estimates give an isomorphism
\[
 L\coloneqq\lS+np_3\colon C^{2,\mu}(\Sph)\cap\HH_3^\perp\longrightarrow C^{0,\mu}(\Sph)\cap\HH_3^\perp.
\]
Near $(p_3,0)$ the map $G$ is real-analytic from $\R\times C^{2,\mu}(\Sph)$ into $C^{0,\mu}(\Sph)$. Indeed, the power series for the reciprocal, the logarithm about $1$ and the exponential converge locally in the Banach algebra $C^{1,\mu}(\Sph)$. By the implicit function theorem the equation
\begin{equation}\label{eq:complement}
 (I-\Pi_3)G(p,h+z)=0
\end{equation}
has a unique small solution $z=z(p,h)\perp\HH_3$, analytic in $(p,h)$ near $(p_3,0)$. We have $z(p,0)=0$ and $D_hz(p,0)=0$, since $G(p,0)=0$ and $D_wG(p,0)=\lS+np$ preserves $\HH_3$. By uniqueness, $z(p,\cdot)$ commutes with orthogonal transformations.

For $Y\in\HH_3\setminus\{0\}$ and $h=sY$ put
\begin{equation}\label{eq:Phi}
 \Phi(p,s,Y)\coloneqq\frac{\E[Y\,G(p,sY+z(p,sY))]}{s\,\E[Y^2]}.
\end{equation}
This function extends analytically to $s=0$, with $\Phi(p,0,Y)=n(p-p_3)$. It is even in $s$, since the antipodal map changes $Y$ into $-Y$. For $w=sY+z(p,sY)$ with $s\ne0$, the equation $\Phi(p,s,Y)=0$ is necessary for $G(p,w)=0$. By \eqref{eq:complement}, $\Phi=0$ means that $G(p,w)\in\HH_3\cap Y^\perp$. Under the symmetry assumption below, $G(p,w)$ is a multiple of $Y$, so $\Phi=0$ is also sufficient.

For a closed subgroup $\Gamma$ of $O(n)$ we denote by a superscript $\Gamma$ the subspace of functions invariant under $\Gamma$.

\begin{proposition}\label{prop:branch}
Suppose that $\HH_3^\Gamma=\R Y$, $Y\neq0$, and put $X\coloneqq C^{2,\mu}(\Sph)^\Gamma$. There exist $s_0>0$ and real-analytic functions $s\mapsto p(s)\in\R$ and $s\mapsto w_s\in X$, $|s|<s_0$, with the following properties.
\begin{enumerate}
\item[\textup{(a)}] $G(p(s),w_s)=0$, $p(0)=p_3$, $w_0=0$ and the $L^2$-orthogonal projection of $w_s$ onto $\R Y$ is $sY$.
\item[\textup{(b)}] $p(-s)=p(s)$ and $w_{-s}(\theta)=w_s(-\theta)$.
\item[\textup{(c)}] In a neighbourhood of $(p_3,0)$ in $\R\times X$ every solution of $G(p,w)=0$ satisfies either $w=0$ or $(p,w)=(p(s),w_s)$ for some $s\neq0$.
\item[\textup{(d)}] $w_s=sY+s^2W+O(s^3)$ in $C^{2,\mu}$, where $W\in X$ is orthogonal to $\HH_3$, and $p(s)=p_3+\kappa s^2+O(s^4)$.
\end{enumerate}
\end{proposition}

\begin{proof}
As in the simple eigenvalue theorem of M.~G. Crandall and P.~H. Rabinowitz \cite[Theorem~1.7]{CR}, it remains to solve one scalar equation. Indeed, if $w\in X$ is a small solution, then $\Pi_3w=sY$ and $w=sY+z(p,sY)$. Conversely, for $w$ of this form, $G(p,w)$ belongs to $\HH_3$ by \eqref{eq:complement} and is invariant under $\Gamma$. It is therefore a multiple of $Y$.

Since $\partial_p\Phi(p_3,0,Y)=n$, the implicit function theorem gives a unique analytic function $p=p(s)$ near $s=0$ such that $p(0)=p_3$ and $\Phi(p(s),s,Y)=0$. This proves (a) and (c) with $w_s\coloneqq sY+z(p(s),sY)$. By evenness and uniqueness, $p(-s)=p(s)$, and the antipodal map takes $w_s$ into $w_{-s}$. Finally, (d) follows by Taylor expansion, with $W=\frac12D_h^2z(p_3,0)[Y,Y]$.
\end{proof}

\subsection{The choice of symmetries}\label{subsec:generators}
For the $\alpha$-Gauss curvature flow, S.~Gao and Y.~Wan \cite[Theorem~1.2]{GW} showed that the direction of bifurcation of the axisymmetric cubic branch depends on the dimension.

For our axisymmetric branch, which we call the zonal branch, we take $\Gamma_\zon\coloneqq \{R\in O(n):\ Re_n=e_n\}$ and
\[
 Y_\zon(x)\coloneqq x_n^3-\frac{3x_n|x|^2}{n+2}.
\]
For the isotropic $L_p$-Minkowski problem, Y.~Liu and J.~Lu \cite[Section~4]{LiuLu} used the symmetries of a regular $n$-simplex. Here we also consider several congruent simplices in mutually orthogonal subspaces.

Let $m,t$ be integers with $m\ge2$, $t\ge1$ and $tm\le n$. Choose mutually orthogonal $m$-dimensional subspaces $E_m^{(1)},\ldots,E_m^{(t)}$ and identify each isometrically with
\[
 \Big\{z\in\R^{m+1}:\ \sum_{j=1}^{m+1}z_j=0\Big\}.
\]
Write $z^{(a)}=(z_{a1},\ldots,z_{a,m+1})$ for the image of the orthogonal projection of $x$ onto $E_m^{(a)}$. On each subspace the permutations of the $m+1$ coordinates are the symmetries of a regular simplex. Let $\Gamma_{m,t}$ be the closed subgroup of $O(n)$ generated by these permutations acting independently, the permutations of the $t$ subspaces through the chosen identifications and all orthogonal transformations of the orthogonal complement of their sum. We put
\[
 Y_{m,t}(x)\coloneqq \sum_{a=1}^t\sum_{j=1}^{m+1}z_{aj}^3.
\]
For $t=1$ we write $E_m$, $z$ and $Y_m$ in place of $E_m^{(1)}$, $z^{(1)}$ and $Y_{m,1}$. For $Y_m$ see also D.~J.~F. Fox \cite[Example~10.7 and Lemma~10.8 in the revised version]{Fox}. For $t>1$ the vertices of the $t$ simplices, normalized to unit length, form a centred tight frame on their span. Distinct vertices have inner product $-1/m$ or $0$. Thus Fox's construction \cite[Theorem~10.5 in the revised version]{Fox} gives $Y_{m,t}$ on this span up to scale.

\begin{lemma}\label{lem:generators}
We have $\HH_3^{\Gamma_{m,t}}=\R Y_{m,t}$ and $\HH_3^{\Gamma_\zon}=\R Y_\zon$. Moreover,
\begin{equation}\label{eq:hessnorms}
 |D^2Y_{m,t}(x)|^2=\frac{36(m-1)}{m+1}\sum_{a=1}^t|z^{(a)}|^2,\quad |D^2Y_\zon(x)|^2=\frac{36}{(n+2)^2}\Big(n(n-1)x_n^2+2\sum_{i<n}x_i^2\Big).
\end{equation}
Here and below $|A|^2\coloneqq \tr(A^TA)$ for a matrix $A$.
\end{lemma}

\begin{proof}
Decompose a $\Gamma_{m,t}$-invariant cubic according to its degree in each subspace and in the orthogonal complement. Every mixed term is linear in at least one of these variables. Averaging over the group acting on that variable gives zero, since there is no nonzero invariant linear form. The orthogonal group of the complement also excludes a cubic in that variable alone, even if the complement has dimension one.

On a single subspace, composing the cubic with the orthogonal projection of $\R^{m+1}$ onto $E_m$ gives a symmetric cubic in $m+1$ variables. It is a linear combination of $\sum z_j^3$, $(\sum z_j)(\sum z_j^2)$ and $(\sum z_j)^3$. On $E_m$ only the first can be nonzero, and its value at $(2,-1,-1,0,\dots,0)$ is $6$. Moreover $\Delta Y_m$ is an invariant linear form, hence zero. For $m=n$ this is the argument of Liu and Lu \cite[(4.3)]{LiuLu}. The permutations of the $t$ subspaces force the coefficients of their cubics to be equal, which gives the line $\R Y_{m,t}$.

For $\Gamma_\zon$ the invariant cubics are spanned by $x_n^3$ and $x_n|x|^2$. Their Laplacians are $6x_n$ and $2(n+2)x_n$, respectively, so their harmonic combinations form the line $\R Y_\zon$.

Let $\mathsf P\coloneqq I-\mathbf 1\mathbf 1^T/(m+1)$ and $D_z\coloneqq \diag(z_1,\ldots,z_{m+1})$. On $E_m$ the Hessian of $Y_m$ is $6\mathsf P D_z\mathsf P$. Since $\sum z_i=0$, we have
\[
 |D^2Y_m|^2=36\tr(\mathsf P D_z\mathsf P D_z)=36\Big(1-\frac2{m+1}\Big)|z|^2.
\]
The Hessians of the $t$ summands act on mutually orthogonal subspaces, so their squared norms add. The second formula in \eqref{eq:hessnorms} follows at once from
\[
 \frac{n+2}{6}D^2Y_\zon(x)=
 \begin{pmatrix}
 -x_n I_{n-1}&-x'\\
 -(x')^T&(n-1)x_n
 \end{pmatrix},\qquad x'\coloneqq (x_1,\ldots,x_{n-1})^T.
\]
\end{proof}

We index the branches by
\[
 \mathcal I_n\coloneqq\{\zon\}\cup\{(m,t)\in\Z^2:\ m\ge2,\ t\ge1,\ tm\le n\}.
\]
For $i\in \mathcal I_n$ let $(p_{i,s},w_{i,s})$ denote the branch given by Proposition~\ref{prop:branch} for $(\Gamma_i,Y_i)$ and let $\kappa_i$ be the corresponding coefficient. Since there are $\lfloor n/m\rfloor$ choices of $t$ for each $m$, we have $|\mathcal I_n|=N_n$. Replacing each floor by $n/m$ makes a total error of at most $n-1$, whence $N_n=n\log n+O(n)$.

\begin{theorem}\label{thm:branches}
Let $n\ge3$. There exist $N_n$ real-analytic families $s\mapsto(p_{i,s},\Omega_{i,s})$, $|s|<s_0$, $i\in \mathcal I_n$, of $\Gamma_i$-invariant domains with the following properties.

\begin{enumerate}
\item[\textup{(a)}] $\Omega_{i,0}$ is a ball and $p_{i,s}=p_3+\kappa_i s^2+O(s^4)$, where $\kappa_i\neq0$ is given in Corollary~\ref{cor:kappa}.
\item[\textup{(b)}] For $s\neq0$, $\Omega_{i,s}$ is a bounded convex domain with $C^\infty$ uniformly convex boundary. It has no centre of symmetry. For $p=p_{i,s}$ its $p$-torsion function $u$ attains its maximum $M$ at exactly one point and $(M-u)^{1/q}$ is convex.
\item[\textup{(c)}] For a fixed $p\ne p_3$, domains on distinct branches are not similar. There exists $\epsilon_n>0$ such that for every $p$ with $0<p_3-p<\epsilon_n$ \textup{(}respectively $0<p-p_3<\epsilon_n$\textup{)} precisely $N_n^-$ \textup{(}respectively $N_n^+$\textup{)} of these branches give a domain at $p$. We have $N_n^-+N_n^+=N_n$ and
\[
 N_n^+=N_n\quad(3\le n\le13),\qquad N_n^+=\lfloor n/2\rfloor\quad(n\ge29).
\]
For $14\le n\le28$ we obtain the following values.
\[
 {\setlength{\arraycolsep}{4pt}
 \begin{array}{c|rrrrrrrrrrrrrrr}
 n&14&15&16&17&18&19&20&21&22&23&24&25&26&27&28\\ \hline
 N_n^-&4&8&13&15&22&25&30&32&36&38&44&47&50&54&59\\
 N_n^+&24&23&22&21&19&17&17&18&17&16&17&16&16&15&15
 \end{array}}
\]
\end{enumerate}
\end{theorem}

Thus $N_n^-$ and $N_n^+$ are lower bounds for the number of pairwise nonsimilar domains other than balls at a fixed $p$ on the respective side of $p_3$. The uniqueness in Proposition~\ref{prop:branch}(c) concerns the prescribed invariant subspace. We do not determine the full symmetry groups of the domains.

\subsection{The bifurcation coefficient}\label{subsec:coefficient}
We shall need the expansion of $\Phi$ for every nonzero $Y\in\HH_3$, including those for which no symmetry has been prescribed. Write $z(p_3,sY)=s^2W+O(s^3)$ and put
\[
 \lambda\coloneqq np_3=3(n+1),\qquad c\coloneqq \frac{p_3-2}{2p_3^2}=\frac{n(n+3)}{18(n+1)^2},\qquad J\coloneqq \E[Y^2],\qquad g\coloneqq |\gS Y|^2.
\]
For $j=0,2,4,6$ let $\Pi_j$ be the orthogonal projection onto $\HH_j$ and set $d_j\coloneqq \lambda-\lambda_j/2$, $M_j\coloneqq \E[(\Pi_jY^2)^2]$.

\begin{lemma}\label{lem:kappa}
The function $W$ satisfies $(\lS+\lambda)W=-\lambda c\,g$. Moreover,
\[
 \Phi(p_3,s,Y)=-n\kappa(Y)s^2+O(s^4),
\]
where
\begin{equation}\label{eq:kappa}
 \kappa(Y)\coloneqq\frac{c}{nJ}\sum_{j\in\{0,2,4,6\}}\Big(d_j^2+\lambda d_j+\frac{\lambda^2c\,\lambda_jd_j}{\lambda-\lambda_j}\Big)M_j.
\end{equation}
\end{lemma}

\begin{proof}
Write $w=sY+z(p_3,sY)$. Since
\[
 C_{p_3}(w)-1=cs^2g+2cs^3(\gS Y\cdot\gS W-Yg)+O(s^4)
\]
and $g$ is even, the terms of order two in \eqref{eq:complement} give the equation for $W$.

To find the coefficient of $s^2$ in $\Phi$ we need not compute the term of order three in $w$. Indeed, multiplying by $Y$ and integrating by parts, we obtain
\[
 sJ\Phi(p_3,s,Y)=\E\big[(C_{p_3}(w)-1)\big(\lambda(1+w)Y-\gS w\cdot\gS Y\big)\big],
\]
since $(\lS+\lambda)Y=0$. The coefficient of $s^3$ on the right is
\[
 -c\,\E\big[g^2+\lambda Y^2g-2\lambda Y\gS Y\cdot\gS W\big]
 =-c\,\E\big[g^2+\lambda Y^2g+\lambda Y^2\lS W\big].
\]
Now $Y^2$ has harmonic components only of degrees $0,2,4,6$, and $g=(\lambda+\lS/2)Y^2$. Thus
\[
 \Pi_jg=d_j\Pi_jY^2,\qquad \Pi_jW=-\frac{\lambda c\,d_j}{\lambda-\lambda_j}\,\Pi_jY^2\qquad(j=0,2,4,6).
\]
By orthogonality the coefficient just computed is $-nJ\kappa(Y)$, with $\kappa(Y)$ given by \eqref{eq:kappa}. The remainder follows from the evenness of $\Phi$.
\end{proof}

In Proposition~\ref{prop:branch} we therefore have $\kappa=\kappa(Y)$, since $\Phi(p(s),s,Y)=0$ and $\partial_p\Phi(p_3,0,Y)=n$.

To evaluate \eqref{eq:kappa} we need only the components of degrees $0$, $2$ and $4$ of the quartic polynomial
\[
 S\coloneqq \frac19|DY|^2,
\]
where $Y$ denotes also the homogeneous harmonic cubic on $\R^n$. To find $M_6$ it suffices to multiply the equation for $Y$ on $\Sph$ by $Y^3$.

\begin{lemma}\label{lem:quartic}
We have
\begin{equation}\label{eq:quartic}
\begin{gathered}
 J=\frac{3\,\E S}{n+4},\qquad M_0=J^2,\qquad M_2=\frac{81\,\E[(\Pi_2S)^2]}{4(n+6)^2},\qquad M_4=\frac{81\,\E[(\Pi_4S)^2]}{(n+8)^2},\\
 (n+10)M_6=2(n+1)M_0+(n+2)M_2-2M_4.
\end{gathered}
\end{equation}
\end{lemma}

\begin{proof}
On $\Sph$ we have $DY=3Y\theta+\gS Y$, so that
\[
 (\lambda+\lS/2)Y^2=g=9(S-Y^2).
\]
Hence $(9+d_j)\Pi_jY^2=9\Pi_jS$. For $j=0,2,4,6$ the values of $9+d_j$ are $3(n+4)$, $2(n+6)$, $n+8$ and $0$, respectively. Since $\Pi_0Y^2=J$, this gives the first four identities.

Next, integrating $\diver_S(Y^3\gS Y)=3Y^2g-\lambda Y^4$, we obtain $3\E[Y^2g]=\lambda\E[Y^4]$, or equivalently $\sum_j(d_j-\lambda/3)M_j=0$. This is the last identity in \eqref{eq:quartic}.
\end{proof}

Since $S$ has degree four,
\[
 \E[(\Pi_4S)^2]=\E[S^2]-(\E S)^2-\E[(\Pi_2S)^2].
\]
Thus we need only $\E S$, $\E[(\Pi_2S)^2]$ and $\E[S^2]$. To compute them we return to the quadratic form $|D^2Y|^2$ of Lemma~\ref{lem:generators}. In an orthonormal basis $e_1,\ldots,e_n$ let
\[
 T_i\coloneqq \tfrac16D^2Y(e_i),\qquad H_{ij}\coloneqq \tr(T_iT_j),\qquad H\coloneqq (H_{ij}).
\]
By linearity of $D^2Y$ we have $|D^2Y(x)|^2=36x^THx$. With $[A,B]\coloneqq AB-BA$ we put
\begin{equation}\label{eq:sigmas}
 \sigma_1\coloneqq \tr H,\qquad \sigma_2\coloneqq \frac{\tr(H^2)}{\sigma_1},\qquad
 \sigma_3\coloneqq \sigma_2-\frac1{\sigma_1}\sum_{i<j}|[T_i,T_j]|^2.
\end{equation}
Here $\sigma_1=\sum_i|T_i|^2>0$ since $Y\ne0$. The first two quantities in \eqref{eq:sigmas} are determined by $|D^2Y|^2$. The commutators in $\sigma_3$ arise when we compute $\E[S^2]$.

\begin{proposition}\label{prop:reductionkappa}
Let
\[
\begin{aligned}
 \cA_n&\coloneqq 5n^3+35n^2-72n-210,\\
 \cB_n&\coloneqq -14n^4-165n^3-509n^2-906n-980,\\
 \cC_n&\coloneqq n^5+11n^4+17n^3-51n^2+6n+280,
\end{aligned}
\]
and $\Dn\coloneqq (n+5)(n+6)(n+7)(n+8)(n+10)$. Then
\begin{equation}\label{eq:reduction}
 -\frac{(n+1)^2\,\Dn}{24\,(n+3)}\,\kappa(Y)=\cA_n\sigma_1+\cB_n\sigma_2+\cC_n\sigma_3.
\end{equation}
\end{proposition}

\begin{lemma}\label{lem:moments}
For $Y=Y_m$ we have
\[
 (m+1)(\sigma_1,\sigma_2,\sigma_3)=\big(m(m-1),\ m-1,\ m-2\big),
\]
and for $Y=Y_\zon$,
\[
 (n+2)^3(\sigma_1,\sigma_2,\sigma_3)=\big((n-1)(n+2)^2,\ n^3-n^2+4,\ (n-2)(n^2-n-3)\big).
\]
\end{lemma}

The proofs are given in Sections~\ref{app:reduction} and~\ref{app:moments} of the appendix. For $Y_{m,t}$ choose an orthonormal basis adapted to the $t$ subspaces and their orthogonal complement. The matrices $T_i$ from distinct subspaces have product zero. Hence $\tr H$, $\tr(H^2)$ and the sum of the squared norms of the commutators are each $t$ times their value for $Y_m$. By Lemma~\ref{lem:moments},
\[
 (m+1)(\sigma_1,\sigma_2,\sigma_3)=\big(tm(m-1),\ m-1,\ m-2\big).
\]

These formulas distinguish the cubics up to multiplication by a nonzero constant and orthogonal changes of variables. Indeed, the $\sigma_i$ are independent of the orthonormal basis by \eqref{eq:three-moments}, and replacing $Y$ by $bY$, $b\ne0$, multiplies each $\sigma_i$ by $b^2$. Thus $\sigma_3/\sigma_2=(m-2)/(m-1)$ determines $m$, and the rank $tm$ of $H$ determines $t$. By \eqref{eq:hessnorms}, the nonzero eigenvalues of $H$ are all equal for $Y_{m,t}$, whereas for $Y_\zon$ there are two distinct positive eigenvalues since $n\ge3$.

\begin{corollary}\label{cor:kappa}
The bifurcation coefficients for the simplex and zonal branches are
\[
 \kappa_{m,t}=-\frac{24(n+3)\,P_n(m,t)}{(m+1)(n+1)^2\Dn},\qquad \kappa_\zon=-\frac{24(n+3)\,\cZ_n}{(n+1)(n+2)^2\Dn},
\]
where
\begin{align*}
 P_n(m,t)&\coloneqq \cA_n\,tm(m-1)+\cB_n\,(m-1)+\cC_n\,(m-2),\\
 \cZ_n&\coloneqq n^6-9n^5-138n^4+31n^3-29n^2-740n-700.
\end{align*}
\end{corollary}

When $t=1$ we write $P_n(m)\coloneqq P_n(m,1)$ and $\kappa_m\coloneqq\kappa_{m,1}$. For instance, in dimension three we have $\kappa_2=691/1716$ and $\kappa_\zon=749/3575$.

\begin{lemma}\label{lem:signs}
\begin{enumerate}
\item We have $\cA_n,\cC_n>0$, $P_n(2)=-(14n^4+155n^3+439n^2+1050n+1400)<0$ and $P_n(n)=(n+1)\cQ_n$, where $\cQ_n\coloneqq n^5-n^4-125n^3-411n^2-16n+420$. Moreover $\cQ_n<0$ for $n\le13$ and $\cQ_n>0$ for $n\ge14$.
\item If $n\le13$, then $P_n(m)<0$ for $2\le m\le n$. If $n\ge14$, then $P_n(m)<0$ for $2\le m\le r_n$ and $P_n(m)>0$ for $r_n<m\le n$, where $m$ is an integer and
\[
 \begin{array}{c|cccccccc}
 n&14&15&16&17&18&19\text{--}21&22\text{--}28&\ge29\\ \hline
 r_n&10&8&7&6&5&4&3&2
 \end{array}
\]
\item We have $\cZ_n<0$ for $3\le n\le17$ and $\cZ_n>0$ for $n\ge18$.
\item For every pair $(m,t)\in\mathcal I_n$ we have $P_n(m,t)\ne0$. It is negative for all such pairs if $n\le13$, and for $m=2$ in every dimension. For $n\ge14$ and $m\ge3$ it is negative precisely when $m\le r_n$ and $t\le T_{n,m}$, where
\[
 T_{n,m}\coloneqq\min\left\{\left\lfloor\frac nm\right\rfloor,\ 1+\left\lfloor\frac{-P_n(m)}{m(m-1)\cA_n}\right\rfloor\right\}.
\]
\end{enumerate}
\end{lemma}

\begin{proof}
Since $\cA_3=24$ and $\cA_n$ increases for $n\ge3$, we have $\cA_n>0$. Also $\cC_n>0$ since $17n^3\ge51n^2$. Direct substitution gives the asserted values of $P_n(2)$ and $P_n(n)$. For $n\ge3$ the functions
\[
 \begin{aligned}
 \frac{\cQ_n}{n^3}&=n^2-n-125-\frac{411}n-\frac{16}{n^2}+\frac{420}{n^3},\\
 \frac{\cZ_n}{n^5}&=n-9-\frac{138}n+\frac{31}{n^2}-\frac{29}{n^3}-\frac{740}{n^4}-\frac{700}{n^5}
 \end{aligned}
\]
are strictly increasing, as is seen by differentiation. Since $\cQ_{13}=-1140$, $\cQ_{14}=76048$, $\cZ_{17}=-36400$ and $\cZ_{18}=2676800$, assertions (i) and (iii) follow.

The quadratic polynomial $P_n(m)$ has positive leading coefficient and $P_n(2)<0$. Consequently it has exactly one root in $(2,\infty)$. This root exceeds $n$ if $n\le13$ and is less than $n$ if $n\ge14$, by (i).

Finally,
\[
 P_n(3)=n^5-17n^4-283n^3-859n^2-2238n-2940.
\]
Thus $P_n(3)/n^5$ is increasing and $P_{29}(3)=795024>0$, so $r_n=2$ for every $n\ge29$. For $14\le n\le28$ the values $P_n(r_n)<0<P_n(r_n+1)$ are given in Appendix~\ref{app:table}.

To prove (iv), observe that
\[
 \frac{P_n(m,t)}{m-1}=tm\cA_n+\cB_n+\frac{m-2}{m-1}\cC_n
 \le\frac{P_n(n)}{n-1}.
\]
This proves the assertion for $n\le13$. Moreover
\[
 P_n(2,t)\le n\cA_n+\cB_n=-(9n^4+130n^3+581n^2+1116n+980)<0.
\]
For $n\ge14$ we have
\[
 P_n(m,t)=P_n(m)+(t-1)m(m-1)\cA_n,
\]
which is positive for $m>r_n$ by (ii). It remains to consider $14\le n\le28$ and $3\le m\le r_n$. For each of these $39$ pairs $(n,m)$, $T_{n,m}$ is the largest admissible integer $t$ for which $P_n(m,t)\le0$. Substitution gives
\[
 \max_{14\le n\le28}\ \max_{3\le m\le r_n}P_n(m,T_{n,m})=P_{14}(7,2)=-10584.
\]
Thus equality to zero is excluded in every case.
\end{proof}

\begin{proof}[Proof of Theorem~\ref{thm:branches}]
Choose $s_0$ small enough for Lemma~\ref{lem:scalar} to apply to all $N_n$ branches and put $\Omega_{i,s}\coloneqq \{v_{w_{i,s}}<1/q\}$, with $p=p_{i,s}$ and $q=p/(p-1)$. By Lemma~\ref{lem:scalar} the radial function is
\[
 R_{i,s}(\theta)=\left(\frac{n}{1+w_{i,s}(\theta)}\right)^{1/p_{i,s}}.
\]
It depends analytically on $s$ in $C^{2,\mu}(\Sph)$. In particular $\Omega_{i,0}$ is the ball of radius $n^{1/p_3}$. Corollary~\ref{cor:kappa} and Lemma~\ref{lem:signs} give $\kappa_i\ne0$, proving (a).

For (b), by Lemma~\ref{lem:scalar} it remains to exclude a centre of symmetry. Any central symmetry of $\Omega_{i,s}$ preserves the torsion function by uniqueness and must therefore fix its unique maximum point $0$. Thus $w_{i,s}$ would be even. Its projection onto $\HH_3$ would then vanish, whereas this projection is $sY_i\ne0$ by invariance and Proposition~\ref{prop:branch}(a).

The domains corresponding to $s$ and $-s$ are congruent by Proposition~\ref{prop:branch}(b). It therefore suffices to consider $s>0$.

Since $\partial_s p_{i,s}=2\kappa_i s+O(s^3)$, we may decrease $s_0$ so that $p_{i,s}$ is strictly monotone for $0<s<s_0$. Thus every $p$ sufficiently close to $p_3$ with $(p-p_3)\kappa_i>0$ is attained for exactly one $s\in(0,s_0)$. We can choose the same $\epsilon_n$ for all $N_n$ branches.

It remains to distinguish the domains up to similarity. Let $L$ be a similarity of ratio $d$ mapping $\Omega_{i,s}$ onto $\Omega_{i',s'}$ for the same exponent $p$, with $s,s'\in(0,s_0)$. The corresponding torsion functions satisfy $u'(Lx)=d^qu(x)$ since $(q-1)(p-1)=1$. Both maxima are $1/q$ and both are attained only at $0$. Hence $d=1$ and $L$ is orthogonal.

Now $w_{i',s'}=w_{i,s}\circ L^{-1}$ and orthogonal transformations commute with the projection onto $\HH_3$. Thus $s'Y_{i'}=sY_i\circ L^{-1}$. By the argument following Lemma~\ref{lem:moments}, we have $i=i'$.

Finally $\kappa_{m,t}$ has the sign of $-P_n(m,t)$ and $\kappa_\zon$ the sign of $-\cZ_n$. By Lemma~\ref{lem:signs}, all branches bifurcate towards $p>p_3$ for $3\le n\le13$. For $n\ge14$ the number bifurcating in this direction is
\[
 N_n^+=\mathbf 1_{\{n\le17\}}+\left\lfloor\frac n2\right\rfloor+\sum_{m=3}^{r_n}T_{n,m}.
\]
The first term counts the zonal branch and the second the pairs with $m=2$. This gives the table in (c) for $14\le n\le28$, and for $n\ge29$ the sum is empty. The other $N_n-N_n^+$ branches bifurcate towards $p<p_3$. This proves (c) and Theorem~\ref{thm:bifurcation}.
\end{proof}

\begin{remark}\label{rem:dual}
One may also compute the bifurcation coefficient by means of the Legendre transform $Z_s\coloneqq v_s^*$ of $v_s\coloneqq v_{w_s}$. It satisfies $\tr\big(D^2H_p(y)\,(D^2Z_s(y))^{-1}\big)=1$ off the origin. Write $Z_s(y)=|y|^{p}(n+\phi_s(y/|y|))/p$, where $p=p(s)$, and put $\tau(s)\coloneqq \E[\phi_sY]/J$. We claim that $\tau$ is real-analytic and odd, with $\tau'(0)=-n$. Consequently
\[
 p=p_3+\frac{\kappa}{n^2}\,\tau^2+O(\tau^4).
\]
Indeed, let $\xi_s\coloneqq Dv_s$ on $\Sph$ and $U_s\coloneqq \xi_s/|\xi_s|$. By strict convexity, superlinear growth and $D^2v_s>0$ off the origin, $Dv_s$ is a diffeomorphism of $\R^n\setminus\{0\}$ onto itself. It maps rays onto rays, so $U_s$ is a diffeomorphism of $\Sph$. Writing $Dv_s(r\theta)=r^{q-1}|\xi_s(\theta)|U_s(\theta)$ in polar coordinates, we find that the Jacobian of $U_s$ is $j_s=\det D^2v_s/((q-1)|\xi_s|^n)$ on $\Sph$. Since $Z_s(\xi_s)=\theta\cdot\xi_s-v_s=(q-1)v_s$, we have
\[
 n+\phi_s(U_s)=\frac{q\,v_s}{|\xi_s|^{p}}=\frac{n}{1+w_s}\Big(1+\frac{|\gS w_s|^2}{p^2(1+w_s)^2}\Big)^{-p/2}\eqqcolon B_s.
\]
Changing variables on the sphere gives $\tau(s)=\E[(B_s-n)\,Y(U_s)\,j_s]/J$.

The functions $B_s$, $U_s$ and $j_s$ depend analytically on $s$ in $C^0(\Sph)$, since $s\mapsto w_s\in C^{2,\mu}$ is analytic and $|\xi_s|$ is bounded away from zero. As $Y$ is a polynomial, $\tau$ is analytic. Also $v_{-s}(x)=v_s(-x)$, whence $Z_{-s}(y)=Z_s(-y)$ and $\tau$ is odd. At $s=0$ we have $U_0=\mathrm{id}$, $j_0=1$, $B_0=n$ and $\partial_s B_s|_{s=0}=-nY$. It follows that $\tau'(0)=-n$, as asserted.
\end{remark}

\subsection{Local rigidity of the ball}\label{subsec:localball}
We now return to \eqref{eq:Phi} without any symmetry assumption. For $3\le n\le13$, the normalized cubic of the regular $n$-simplex minimizes $\kappa(Y)$ among all cubic harmonics with $\E[Y^2]=1$.

\begin{lemma}\label{lem:contraction}
For every $Y\in\HH_3\setminus\{0\}$ we have
\[
 \sigma_3\le\frac{n-2}{n-1}\,\sigma_2.
\]
If $3\le n\le13$, then
\[
 \frac{\kappa(Y)}{\E[Y^2]}\ge\frac{\kappa_n}{\E[Y_n^2]}>0.
\]
\end{lemma}

The first assertion amounts to the classical estimate $2|\mathrm{Ric}|^2\le(n-1)|R|^2$ for the algebraic curvature tensor $R_{ijkl}\coloneqq[T_i,T_j]_{kl}$, for which $\sum_jR_{ijkj}=-H_{ik}$. For the general inequality see S.~Tanno \cite[p.~35, (i)]{Tanno} and the references therein. We give the short proof in our notation.

\begin{proof}
Choose an orthonormal basis in which $H$ is diagonal and put $T_{ijk}\coloneqq(T_i)_{jk}$. By symmetry and the identity $\sum_jT_{jjk}=0$, we have
\[
 \sum_j[T_i,T_j]_{ij}=\sum_{j,k}\big(T_{iik}T_{jjk}-T_{ijk}^2\big)=-H_{ii}.
\]
The term with $j=i$ vanishes. By the Cauchy--Schwarz inequality and the skew-symmetry of the commutators,
\[
 \tr(H^2)\le(n-1)\sum_{i\ne j}\big([T_i,T_j]_{ij}\big)^2
 \le(n-1)\sum_{i<j}|[T_i,T_j]|^2.
\]
This proves the first assertion by \eqref{eq:sigmas}. Since $\sigma_1\le n\sigma_2$ and $\cA_n,\cC_n>0$, we obtain, for $3\le n\le13$,
\[
 \begin{aligned}
 \cA_n\sigma_1+\cB_n\sigma_2+\cC_n\sigma_3
 &\le\Big(n\cA_n+\cB_n+\frac{n-2}{n-1}\,\cC_n\Big)\sigma_2\\
 &=\frac{P_n(n)}{n-1}\,\sigma_2\le\frac{P_n(n)}{n(n-1)}\,\sigma_1<0.
 \end{aligned}
\]
In the last step we used $P_n(n)<0$ (Lemma~\ref{lem:signs}\textup{(i)}). For $Y_n$ we have $\sigma_1=n\sigma_2$ and $\sigma_3=(n-2)\sigma_2/(n-1)$ by Lemma~\ref{lem:moments}, so both bounds are attained. Since $\E[Y^2]=6\sigma_1/[n(n+2)(n+4)]$ by \eqref{eq:quartic} and \eqref{eq:three-moments}, the result follows from \eqref{eq:reduction}.
\end{proof}

\begin{proposition}\label{prop:localsphere}
Let $3\le n\le13$. If $p\le p_3$, $G(p,w)=0$ weakly on $\Sph$ and $|p-p_3|+\|w\|_{W^{1,\infty}(\Sph)}$ is sufficiently small, then $w=0$.
\end{proposition}

\begin{proof}
Fix $\mu=1/2$. Suppose first that $w$ is small in $C^{2,\mu}$. If $w\ne0$, then $h=\Pi_3w\ne0$ by uniqueness in \eqref{eq:complement}. Write $h=sY$ with $s>0$ and $\E[Y^2]=1$. We must have $\Phi(p,s,Y)=0$.

By Lemma~\ref{lem:contraction}, $\kappa(Y)$ is bounded away from zero on the unit sphere of $\HH_3$. The expansion in Lemma~\ref{lem:kappa} is uniform on this sphere by analyticity and compactness. Recalling that $\partial_p\Phi(p_3,0,Y)=n$, we obtain
\[
 \Phi(p_3,s,Y)<0,\qquad \partial_p\Phi(p,s,Y)>0
\]
for every such $Y$ if $s>0$ and $|p-p_3|+s$ is sufficiently small. Thus $p>p_3$, a contradiction.

It remains to justify the use of \eqref{eq:complement} for a weak solution. Put $\widehat w\coloneqq h+z(p,h)$, where $h=\Pi_3w$. Since $\HH_3$ is finite dimensional, $\widehat w$ is small in $C^{2,\mu}$ as $|p-p_3|+\|w\|_{W^{1,\infty}}$ tends to zero. Set $d\coloneqq w-\widehat w$ and $N_p(f)\coloneqq G(p,f)-Lf$. Extending $\Pi_3$ by duality, we have
\[
 \Pi_3d=0,\qquad Ld=-(I-\Pi_3)\big(N_p(w)-N_p(\widehat w)\big).
\]
Expansion in spherical harmonics gives
\[
 \|d\|_{H^1}\le\left(\sup_{j\ne3}\frac{1+\lambda_j}{|\lambda_3-\lambda_j|}\right)\|Ld\|_{H^{-1}}.
\]
The supremum is finite. In the expression
\[
 N_p(f)=\diver_S\big((C_p(f)-1)\gS f\big)+np(1+f)(C_p(f)-1)+n(p-p_3)f
\]
the vector field and the terms outside the divergence have vanishing first derivatives with respect to $(f,\gS f)$ at $(p,f,\gS f)=(p_3,0,0)$. Thus the mean value theorem, followed by testing against functions in $H^1$, gives
\[
 \|N_p(w)-N_p(\widehat w)\|_{H^{-1}}\le o(1)\|d\|_{H^1}.
\]
It follows that $d=0$. Hence $w=\widehat w$ and the first part of the proof applies.
\end{proof}

\begin{proof}[Proof of Theorem~\ref{thm:localball}]
Suppose on the contrary that there is a sequence of counterexamples with $p\le p_3$ and $p\to p_3$. By translation and dilation we may assume that their closures converge to the closed unit ball in Hausdorff distance. We omit the index of the sequence. By convexity, comparison of the support functions gives
\[
 B_r(0)\subset\Omega\subset B_R(0),\qquad r,R\to1.
\]
Let $x_0$ be the maximum point of $u$. Comparing $u$ with the torsion functions of the two balls, at $0$ and at $x_0$, respectively, we obtain
\[
 r^q\le qn^{q-1}M\le R^q-|x_0|^q.
\]
Consequently $x_0\to0$ and $K\coloneqq(qM)^{-1/q}(\Omega-x_0)$ lies between two concentric balls about $0$ whose radii tend to $n^{1/p_3}$. Its gauge $\rho\coloneqq\rho_K$ therefore tends uniformly to $n^{-1/p_3}$ on $\Sph$.

Subadditivity gives $D\rho(\theta)\cdot y\le\rho(y)$ at every point of differentiability. By homogeneity and polar integration, $\rho$ is differentiable at almost every point of $\Sph$. Since $D\rho(\theta)\cdot\theta=\rho(\theta)$, we have
\[
 |\gS\rho|^2\le\big(\max_{\Sph}\rho\big)^2-\big(\min_{\Sph}\rho\big)^2=o(1)\quad\text{a.e. on }\Sph.
\]
Thus $w\coloneqq n\rho^p-1$ tends to zero in $W^{1,\infty}(\Sph)$. By \eqref{eq:vw} we have $v_w=\rho^q/q$, so that $\Delta_pv_w=1$ weakly by Proposition~\ref{prop:reduction}(a). The formula for $\F_p(Dv_w)$ in Lemma~\ref{lem:scalar} holds almost everywhere by the chain rule. Applying Lemma~\ref{lem:testing}(a) to this flux gives $G(p,w)=0$ weakly on $\Sph$. Hence $w=0$ by Proposition~\ref{prop:localsphere}. It follows that $K$ and therefore $\Omega$ are balls, a contradiction.
\end{proof}

\appendix

\section{Computation of the bifurcation coefficients}\label{app:algebra}

\subsection{Proof of Proposition~\ref{prop:reductionkappa}}\label{app:reduction}
Eliminating $M_6$ by \eqref{eq:quartic} reduces the computation of $\kappa(Y)$ to three moments of $S$. We first express these moments in terms of the quantities in \eqref{eq:sigmas}. For $k\ge1$ put $\pch nk\coloneqq n(n+2)\cdots(n+2k-2)$. We shall prove that
\begin{equation}\label{eq:three-moments}
 \begin{aligned}
 \pch n2\,\E S&=2\sigma_1,\\
 \pch n2\,\E[(\Pi_2S)^2]&=\frac{32\sigma_1}{(n+4)^2}\Big(\sigma_2-\frac{\sigma_1}n\Big),\\
 \pch n4\,\E[S^2]&=4\sigma_1(\sigma_1+10\sigma_2+4\sigma_3).
 \end{aligned}
\end{equation}
In particular the quantities in \eqref{eq:sigmas} are independent of the choice of the orthonormal basis.

The matrices $T_i$ are symmetric and traceless since $Y$ is harmonic. Since $(T_i)_{jk}=\partial_{ijk}Y/6$ is symmetric in all three indices, we have
\[
 \tfrac13\partial_iY=x^TT_i x,\qquad S=\sum_i(x^TT_i x)^2,\qquad \sum_i T_i^2=H.
\]
Indeed, the $(j,k)$ entry of $\sum_iT_i^2$ is $\sum_{i,l}(T_j)_{il}(T_k)_{il}=H_{jk}$. Thus $\Delta S=8x^THx$. Decomposing $S$ into harmonic components and using $\Delta(|x|^2Q)=2(n+4)Q$ for a harmonic quadratic $Q$, we obtain on $\Sph$
\[
 4(n+2)\E S+2(n+4)\Pi_2S=8\theta^TH\theta.
\]
Taking the mean gives the first identity in \eqref{eq:three-moments}. The second follows from
\[
 \Pi_2S=\frac4{n+4}\Big(\theta^TH\theta-\frac{\tr H}n\Big),\qquad
 \pch n2\,\E[(\theta^TH\theta)^2]=(\tr H)^2+2\tr(H^2).
\]

To compute $\E[S^2]$, let $X$ be a standard Gaussian vector in $\R^n$ and denote expectation by $\E_X$. By polar coordinates $\E_X[S(X)^2]=\pch n4\,\E[S^2]$. For any symmetric traceless matrix $A$ we have
\[
 \E_X[(X^TAX)^4]=12\big(\tr(A^2)\big)^2+48\tr(A^4).
\]
In fact, diagonalizing $A$, we can write $X^TAX$ in distribution as $\sum_i a_i(X_i^2-1)$, where $a_i$ are the eigenvalues of $A$. The formula follows by independence, since the second and fourth moments of $X_i^2-1$ are $2$ and $60$, respectively.

Replacing $A$ by $sA+tB$ for two such matrices and comparing the coefficients of $s^2t^2$, we obtain
\[
 \begin{aligned}
 \E_X[(X^TAX)^2(X^TBX)^2]
 &=4\tr(A^2)\tr(B^2)+8(\tr(AB))^2\\
 &\quad+32\tr(A^2B^2)+16\tr(ABAB).
 \end{aligned}
\]
Now $|[A,B]|^2=2\tr(A^2B^2)-2\tr(ABAB)$. Taking $A=T_i$, $B=T_j$ and summing over $i,j$, we find
\[
 \E_X[S(X)^2]=4(\tr H)^2+56\tr(H^2)-16\sum_{i<j}|[T_i,T_j]|^2,
\]
since $\sum_{i,j}\tr(T_i^2T_j^2)=\tr(H^2)=\sum_{i,j}(\tr(T_iT_j))^2$. This proves the last identity in \eqref{eq:three-moments}.

We now return to \eqref{eq:kappa}. Denote by $e_j$ the coefficient of $M_j$ inside the sum. Eliminating $M_6$ by \eqref{eq:quartic} replaces $e_j$, for $j=0,2,4$, by
\[
 f_j\coloneqq e_j+\frac{d_j-n-1}{n+10}\,e_6.
\]
Using $\lambda=3(n+1)$ and $\lambda^2c=n(n+3)/2$, we obtain
\[
 \Dn f_0=36(n+4)\,F_n,\qquad \Dn f_2=2(n+6)^2\,G_n,\qquad \Dn f_4=-2(n+6)(n+8)^2\,\cC_n,
\]
where
\[
 \begin{aligned}
 F_n&\coloneqq (n+1)(n+5)(n+6)(n+8)(n^2+7n+14),\\
 G_n&\coloneqq (n+2)(n+5)(n+8)(n^3+20n^2+49n+84).
 \end{aligned}
\]
By \eqref{eq:quartic} and \eqref{eq:three-moments},
\[
 J=\frac{6\sigma_1}{\pch n3},\qquad M_0=J^2,\qquad M_2=\frac{648\,\sigma_1}{(n+4)^2(n+6)^2\pch n2}\Big(\sigma_2-\frac{\sigma_1}{n}\Big),
\]
and $M_4=81(\E[S^2]-(\E S)^2-\E[(\Pi_2S)^2])/(n+8)^2$. Substituting these expressions, we obtain
\[
 \begin{aligned}
 -\frac{(n+1)^2\Dn}{24(n+3)}\,\kappa(Y)
 &=-\frac{F_n\,\sigma_1}{2\pch n2}-\frac{G_n+4(n+6)\cC_n}{2(n+4)}\Big(\sigma_2-\frac{\sigma_1}n\Big)\\
 &\quad+\frac{\cC_n}{4}\Big(\sigma_1+10\sigma_2+4\sigma_3-\frac{(n+4)(n+6)}{\pch n2}\,\sigma_1\Big).
 \end{aligned}
\]
Collecting the coefficients of $\sigma_2$ and $\sigma_1$, we see that \eqref{eq:reduction} reduces to the identities
\[
 2(n+4)\,\cB_n=(n-4)\,\cC_n-G_n,\qquad 2\pch n2\,\cA_n=(n-2)\,\cC_n-2(n+2)\,\cB_n-F_n,
\]
which follow by expansion.

\subsection{Proof of Lemma~\ref{lem:moments}}\label{app:moments}
\emph{Simplex.} Choose an orthonormal basis with $e_1,\ldots,e_m$ in $E_m$ and put $N\coloneqq m+1$. By \eqref{eq:hessnorms}, $H$ is $(m-1)/N$ times the orthogonal projection onto $E_m$. Hence
\[
 \sigma_1=\frac{m(m-1)}N,\qquad \sigma_2=\frac{m-1}N.
\]
For $i\le m$ let $u_i\coloneqq z(e_i)$. On $E_m$ we have $T_i=\mathsf P D_{u_i}\mathsf P$, with the notation of Lemma~\ref{lem:generators}, and $T_i$ vanishes on $E_m^\perp$. For $i>m$ we have $T_i=0$. Since the diagonal matrices $D_{u_i}$ commute and $D_{u_i}\mathbf 1=u_i$, we obtain
\[
 [T_i,T_j]=\frac{u_ju_i^T-u_iu_j^T}N\quad\text{on }E_m\qquad (i,j\le m).
\]
The vectors $u_i$ are orthonormal. Thus each of the $m(m-1)/2$ pairs $i<j\le m$ contributes $2/N^2$ to the sum in \eqref{eq:sigmas}, whence $\sigma_3=(m-2)/N$.

\emph{Zonal.} Put $N\coloneqq n+2$. By \eqref{eq:hessnorms},
\[
 N^2H=\diag(2,\ldots,2,n(n-1)),\qquad
 \sigma_1=\frac{n-1}N,\qquad \sigma_2=\frac{n^3-n^2+4}{N^3}.
\]
Writing $E_{ij}\coloneqq e_ie_j^T$, we have
\[
 NT_i=-E_{in}-E_{ni}\quad(i<n),\qquad NT_n=nE_{nn}-I.
\]
It follows by multiplication that $N^4|[T_i,T_j]|^2$ is $2$ for $i<j<n$ and $2n^2$ for $i<j=n$. Consequently
\[
 \sum_{i<j}|[T_i,T_j]|^2=\frac{(n-1)(n-2+2n^2)}{N^4},\qquad
 \sigma_3=\frac{(n-2)(n^2-n-3)}{N^3}.
\]

\subsection{Values at the change of sign}\label{app:table}
For $14\le n\le28$ we give the values of $P_n$ at the two consecutive integers on either side of its root in $(2,\infty)$.
\begin{center}\small
\begin{tabular}{rrr@{\qquad}rrr}
\toprule
$n$&$P_n(r_n)$&$P_n(r_n+1)$&$n$&$P_n(r_n)$&$P_n(r_n+1)$\\ \midrule
14&$-214200$&$66444$&22&$-2310036$&$683700$\\
15&$-274160$&$69000$&23&$-2273040$&$1670328$\\
16&$-123348$&$357044$&24&$-2141196$&$2959340$\\
17&$-88722$&$574560$&25&$-1892640$&$4603350$\\
18&$-294776$&$608328$&26&$-1503036$&$6660252$\\
19&$-913860$&$299000$&27&$-945456$&$9193460$\\
20&$-567900$&$1144200$&28&$-190260$&$12272148$\\
21&$-48118$&$2295496$&&&\\ \bottomrule
\end{tabular}
\end{center}
Since $P_n(2)<0$ and $P_n$ has only one root greater than $2$, the two signs in each row determine $r_n$.

\section*{Use of generative AI}
The author used ChatGPT (OpenAI) and Claude (Anthropic) as aids in developing and checking mathematical arguments and computations, reviewing the literature, and preparing and revising the manuscript. The author takes full responsibility for the content of this article.

\end{document}